\documentclass[11pt]{article}
\usepackage[utf8]{inputenc}
\usepackage[T1]{fontenc}
\usepackage{lmodern}
\usepackage{amsmath,amssymb,amsthm}
\usepackage[margin=1in]{geometry}
\usepackage{microtype}
\usepackage{xcolor}
\usepackage[colorlinks=true,linkcolor=blue!50!black,citecolor=blue!50!black,urlcolor=blue!50!black]{hyperref}

\newtheoremstyle{offprint}{\topsep}{\topsep}{\itshape}{}{\bfseries}{.}{ }%
  {\thmnumber{#2.}\thmnote{ #3}}
\theoremstyle{offprint}
\newtheorem{result}{Result}[section]
\newtheoremstyle{offprintup}{\topsep}{\topsep}{\upshape}{}{\bfseries}{.}{ }%
  {\thmnumber{#2.}\thmnote{ #3}}
\theoremstyle{offprintup}
\newtheorem{resultup}[result]{Result}
\newcommand{\Rc}{\mathcal{R}}
\newcommand{\E}{\mathrm{E}}
\newcommand{\V}{\mathcal{V}}

\title{Ramsey's Theorem in algebraic semigroups}
\author{Peter M. Higgins}
\date{}

\begin{document}
\maketitle

\begin{center}
\small\emph{Originally published in:}\\
Proceedings of the First International Tainan--Moscow Algebra Workshop (Tainan, 1994),\\
eds.\ Y.~Fong, U.~Knauer and A.\,V.~Mikhalev,\\
Walter de Gruyter \& Co., Berlin--New York, 1996, pp.~1--36.\\
Volume DOI: \href{https://doi.org/10.1515/9783110883220}{10.1515/9783110883220}
\end{center}

\section{Introduction}

In this series of talks I intend to give an introduction to several active areas in algebraic
semigroup theory, some of which have been featured in the recent book~\cite{r30}. The
topics to be covered are quite distinct, but all involve finiteness in some form or other,
which tends to give each a combinatorial flavour. My intention is to use this as my
unifying theme but that in itself leaves such a broad selection of material on offer
as to make the choice of starting point difficult, and the problem of finishing more
difficult still. In order to draw the central thread more tightly therefore, all the subjects
discussed will feature an application of Ramsey's Theorem.

Ramsey's Theorem has become a fundamental cornerstone of combinatorics. Its
history seems to me (a non-expert) similar to that of Hall's Theorem on transversals---both
results are relatively modern, are simple to state, and short proofs can be found
which are both elementary and elegant. They each address basic combinatorial questions,
and so, inevitably I suppose, their application has become widespread throughout
mathematics. This in turn led to a growth in similar results and proof ideas, which shed
light on earlier work. (I have in mind Menger's Theorem on vertex disjoint chains
in a graph, which pre-dates and implies Hall's `Marriage Theorem', which states that
given any two collections, one consisting of $n$ men, the other of women, each man
may marry a woman that he knows if and only if each subset of $k$ men collectively
knows at least $k$ women, $k = 1, 2, \ldots$. This can, of course, be formulated in terms of
the existence of matchings within bipartite graphs, see~\cite{r59}.) Indeed Ramsey Theory
has emerged as a burgeoning subject in its own right. However, although many books
prove the Marriage Theorem, treatments of Ramsey's Theorem are less common. For
this reason I record the proofs here. My source is essentially~\cite{r21}.

In this section we shall prove both the infinite and finite versions of Ramsey's Theorem,
and give three immediate applications to finite semigroups. In particular, we
shall prove a result of Simon that any finitely generated semigroup with only finitely
many non-idempotents is itself finite. In Section~2 we shall identify which permutation
identities have the \emph{finite basis property}, meaning that any semigroup variety admitting
such an identity necessarily has a finite set of defining identities. In Section~3 we
move from varieties to so-called pseudovarieties of finite monoids and give a Ramsey
% --- end of offprint page 1 ---

% --- offprint page 2 ---
style proof of Reiterman's Theorem, which says that any collection of finite semigroups
closed under the taking of homomorphic images, subsemigroups, and finite
direct products can be defined by a sequence of so-called pseudoidentities. The fourth
section begins with a combinatorial proof of Isbell's Zigzag Theorem characterizing
semigroup dominions, from which point we harness the Zigzag Theorem and Ramsey's
Theorem in tandem to prove that any epimorphism from a finite commutative
semigroup is necessarily surjective. In the final section we introduce Nambooripad's
idea of the biordered set of idempotents of a semigroup, and use Ramsey to prove a
result of Easdown that it is possible to decide, in an effective way, whether or not a
given finite biordered set arises from a finite semigroup.

We shall write $N$ to denote the set of positive integers, $N=\{1,2,\ldots\}$, and denote
the set $\{1,2,\ldots,n\}$ by $[n]$. The cardinality of a set $X$ will be written as $|X|$. By a
\emph{graph} $G$ we shall mean a countable collection $V$ of vertices together with a collection
$E$ of edges which is a set of unordered pairs, $\{u,v\}$ $\forall u,v\in V$. Our graphs will
have no multiple edges, nor loops. A graph is \emph{complete} if $\{u,v\}\in E$ for each pair
of distinct vertices $u,v\in V$. The complete graph on $n\in N$ vertices will be denoted
by $K_n$. By an \emph{$r$-colouring} of a graph $G$, we mean an assignment of a label to each of
the edges of $G$ drawn from $[r]$; in other words a function $\chi\colon E\to[r]$. A graph is
\emph{monochromatic} if all of its edges have the same colour.

\begin{result}[Ramsey's Theorem \textmd{(Infinite Version)}]\label{thm:1.1}
Let $G$ be an $r$-coloured complete graph
on the vertex set $N$. Then $G$ has a monochromatic subgraph isomorphic to $G$.
\end{result}

\begin{proof}
Define a decreasing chain, $S_1,S_2,\ldots$, of infinite subsets of $N$, together with
elements $x_i\in S_i$ as follows. Put $S_1=N$ and choose $x_1\in S_1$ arbitrarily. Given $x_i\in
S_i$, let $S_{i+1}$ be any infinite subset of $S_i$ such that each of the edges $\{x_i,y\}$, $y\in S_{i+1}$, are
all of the one colour -- this is possible as there are infinitely many edges $\{x_i,y\}$, $y\in S_i$
and only finitely many colours by which they are labelled. The sequence $x_1,x_2,\ldots$
then has the property that for any fixed $i\in N$, $\chi\{x_i,x_j\}=\chi\{x_i,x_k\}$ for any $j,k>i$,
as both $x_j$ and $x_k$ lie in $S_{i+1}$. We thus have a well-defined function $\chi^*$ whereby
$\chi^*(x_i)=\chi(x_i,x_j)$, $(j>i)$. Again, since there are only finitely many colours, we
may extract an infinite subsequence $y_1,y_2,\ldots$ from the sequence $(x_i)$ such that $\chi^*(y_i)$
is the same colour, $j$ say, for all of the $y_i$. The complete subgraph of $G$ with vertex set
$\{y_1,y_2,\ldots\}$ is then a required monochromatic copy of $G$, as every edge is coloured $j$.
\end{proof}

We can give an immediate application to semigroups. Throughout we shall write
$E=\E(S)$ for the set of idempotents of a semigroup $S$.

\begin{result}[Lemma]\label{lem:1.2}
Let $S$ be a finite semigroup and $s=a_1,a_2,\ldots$ an infinite sequence of
elements drawn from $S$. Then there exists an infinite ascending sequence $i_1<i_2<\cdots$
of positive integers such that for any $j<k$, the product $a_{i_j}a_{i_j+1}\cdots a_{i_k-1}=e$, where
$e\in\E(S)$ is some fixed idempotent of $S$. (The indices, and $e$, depend on $s$.)
\end{result}

% --- offprint page 3 ---
\begin{proof}
Take the complete graph $G$ on vertex set $\mathbb{N}$ and label the edge from $i$ to $j$ ($i<j$)
by the product $a_ia_{i+1}\cdots a_{j-1}$. Since $S$ is finite, this in effect gives an $r$-colouring of
$G$, where $r=|S|$. By Ramsey's Theorem, $G$ contains a monochromatic copy $G'$ of
itself with each edge labelled by some $e\in S$. Take any 3 vertices, $i,j,k$ of $G'$
with $i<j<k$. We have $e=a_ia_{i+1}\cdots a_{j-1}=a_ja_{j+1}\cdots a_{k-1}=a_ia_{i+1}\cdots a_{k-1}$,
but since the product of the first two is equal to the third, we have $e^2=e$, as required.
\end{proof}

For an infinite sequence $s=a_1,a_2,\ldots$ of elements drawn from a semigroup $S$
we shall call any product of the form $a_ia_{i+1}\cdots a_j$ ($i\le j$) a \emph{factor} of $s$, and denote
it by $A_{ij}$. When $i=1$ we shall just write $A_{1j}$ as $A_j$ and call $A_j$ a \emph{left factor} of $s$.
Lemma~\ref{lem:1.2} tells us more about factors in the case where $S$ is finite. Of course, the
$\Rc$-classes of the factors $A_1,A_2,\ldots$ represent a descending chain which must stabilize
when $S$ is finite. The lemma tells us additionally that, for some indices $i\le j$, the factor
$A_{ij}\in\E(S)$ and that $A_{ik}\,\Rc\,A_{ij}$ for all $k\ge j$; it follows that, for sufficiently large $i$, all
factors $A_{ij}$ belong to the same regular $\Rc$-class.

Lemma~\ref{lem:1.2} will be all the assistance from Ramsey needed in our work in Section~4.
It does however have the obvious shortcoming that it provides no bounds whatever on
the integers $i_1,i_2,\ldots$ which, conceivably, may be forced to take on arbitrarily large
values as we range over all possible sequences drawn from a fixed finite semigroup
$S$. However, this is not the case, and we can gain some control over these indices
through a finite version of Ramsey's Theorem which says that any sufficiently large
$r$-coloured complete graph has a monochromatic complete subgraph of a prescribed
order.

\begin{result}[Ramsey's Theorem \textmd{(Finite Version)}]\label{thm:1.3}
Let $r,m\ge 1$ be positive integers. Then
there exists a positive integer $n=R(m,r)$ such that for every complete finite graph
$G$ having at least $n$ vertices and for every $r$-colouring of the edges of $G$, there is a
monochromatic subgraph of $G$ isomorphic to $K_m$.
\end{result}

As is often the case, infinite systems can be easier to handle than their finite
analogues. In this instance the aspect of the infinite case that simplifies the proof is
the characteristic property of infinite sets, first pointed out by Galileo, that they possess
proper subsets of the same cardinality. The proof of the finite version is essentially
the same as the infinite case, except that more care must be taken to ensure that the
sets in our decreasing chain are large enough to guarantee that the construction does
not run aground in the shallow waters of the empty set.

\begin{proof}[Proof of \ref{thm:1.3}]
Clearly $R(m,1)=m$, so henceforth take $r\ge 2$. We show that a
sufficiently large value of $n$ is given by
\[
n = 1+r+r^2+\cdots+r^{r(m-1)} = \bigl(r^{r(m-1)+1}-1\bigr)/(r-1),
\]
so let us suppose that $G=K_n$, with vertex set $S$ and edge set $E$, and fix an arbitrary
$r$-colouring $\chi\colon E\to[r]$ of $E$. We recursively build sets $S_1,S_2,\ldots,S_{r(m-1)+1}$ and
% --- offprint page 4 ---
choose elements $x_i\in S_i$ as follows. Put $S_1=S$, and choose $x_1\in S_1$ arbitrarily. Having
selected $S_i$ and $x_i\in S_i$ we put $T_j=\{u\in S_i : \chi\{x_i,u\}=j\}$, $j=1,2,\ldots,r$. Set
$S_{i+1}=T_j$, where $T_j$ is chosen to have the largest order among the sets $T_1,T_2,\ldots,T_r$.
Since $|T_1|+|T_2|+\cdots+|T_r|=|S_i|-1$, it follows that $|S_{i+1}|\ge(|S_i|-1)/r$. From
this, together with the initial condition that $|S_1|=1+r+\cdots+r^{r(m-1)}$, it follows by
induction that $|S_{i+1}|\ge 1+r+\cdots+r^{r(m-1)-i}$, and in particular $|S_{r(m-1)+1}|\ge 1$.
Hence the set $X=\{x_1,x_2,\ldots,x_{r(m-1)+1}\}$ can be formed by this procedure.

We next introduce a new colouring $\chi^*\colon X\to[r]$ by putting $\chi^*(x_i)=j$ where
$j=\chi\{x_i,y\}$ $\forall y\in S_{i+1}$. Since this colouring partitions $X$ into $r$ sets and $|X|=
r(m-1)+1$ it follows that there exists a subset $Y=\{y_1,y_2,\ldots,y_m\}$ of $X$ such that
$\chi^*(y_i)=j$ for some particular colour $j$. The complete subgraph of $G$ with vertex set
$Y$ is then the required monochromatic copy of $K_m$.
\end{proof}

The finite version of the Ramsey Theorem given above is about the existence
of monochromatic colourings of sets of pairs of sufficiently large sets. The general
Ramsey Theorem has as its subject colourings of $k$-sets of sufficiently large sets.

\begin{result}[Ramsey's Theorem \textmd{(Unabridged)}]\label{thm:1.4}
For any three positive integers $m,r,k$ with
$r\ge 1$, $m\ge k$ there exists a positive integer $n=R(m,r,k)$ such that for every finite
set $S$ having at least $n$ members and for every colouring in $r$ colours of the subsets
of $S$ having $k$ elements there exist a subset $F$ of $S$ with $m$ elements such that every
subset of $F$ of order $k$ has the same colour.
\end{result}

Our Theorem~\ref{thm:1.3} expresses in the language of graph theory the special case of
Theorem~\ref{thm:1.4} in which $k=2$. The case where $m=2$, $k=1$ is often called the Pigeon
Hole Principle: if $r+1$ letters are posted in $r$ pigeon holes, then at least one pigeon
hole contains 2 letters. This is equivalent to the statement that $R(2,r,1)=r+1$. The
case where $k=1$, and $m$ is unrestricted, is thus a generalization of the Pigeon Hole
Principle for it amounts to saying that if the members of an $n$-set ($n\ge R(m,r,1)$) are
given an $r$-colouring then there is a monochromatic $m$-subset. The value of $R(m,r,1)$
is evidently $r(m-1)+1$, a fact that was used in the proof of Theorem~\ref{thm:1.3}. Ramsey's
Theorem can therefore be viewed as a generalization of the Pigeon Hole Principle,
a fact which itself suggests that we should expect the theorem to arise frequently,
for the Pigeon Hole Principle is used time and again throughout mathematics -- as
semigroupists we need look no further than the Pumping Lemma of automata theory,
where we argue that if a word of length $r+1$ is accepted by an automaton with $r$ states
then some state is visited twice, causing a loop in the corresponding path, and forcing
a sequence of words of the form $uw^iv$, $i=1,2,\ldots$ to be accepted by the automaton.
It would seem natural to expect therefore that more subtle Pumping Lemmas might
be derived through application of the Ramsey Theorem, and this is implicitly done in~\cite{r24}.

The infinite version of the Pigeon Hole Principle is merely the observation that
if we have an infinite number of letters to post into finitely many slots then at least
one slot must contain infinitely many of them. This is a weak version of the infinite
% --- offprint page 5 ---
Ramsey Theorem (in which edge colouring is replaced by vertex colouring) and it shall
be used (countably many times) in our proof of Reiterman's Theorem. The unabridged
Ramsey Theorem can also be put into a graph theoretic framework by passing from
graphs, (the edge sets of which are pairs) to \emph{hypergraphs} in which ordinary edges are
replaced by $k$-sets (see~\cite{r21}).

The general theorem is proved by induction on $k$ (see Theorem~2, p.~7 of~\cite{r21}), but
involves no new ideas, and Theorem~\ref{thm:1.3} is adequate for our purposes. Indeed we can
now prove our bounded version of Lemma~\ref{lem:1.2}.

\begin{result}[Lemma]\label{lem:1.5}
Let $S$ be a finite semigroup of order $r$, $m$ a positive integer, and $a_1,a_2,\ldots$
an infinite sequence of elements drawn from $S$. Then there exists a positive integer
$n=n(S,m)$ such that there are indices $i_1<i_2<\cdots<i_{m+1}\le n$, together with
an idempotent $e\in S$, for which, for all $1\le j<k\le m+1$, $a_{i_j}a_{i_j+1}\cdots a_{i_k-1}=e$.
(Again, the indices and the idempotent, depend on $s$.)
\end{result}

Lemma~\ref{lem:1.2} can be strengthened in another way. In the paper~\cite{r12} T.\,C.~Brown
showed that the lengths $i_{j+1}-i_j$ of the factorizations of the idempotents can be
bounded independently of $m$. Brown credits the first proof of this lemma to Justin~\cite{r39},
who discovered it as a consequence of the following result, also due to Brown~\cite{r11}, \cite{r12}.

\begin{result}[Lemma]\label{lem:1.6}
Let $X=\{x_1,x_2,\ldots,x_m\}$ be a finite set, and let $s=a_1,a_2,\ldots$ be an
infinite sequence drawn from $X$. (We express this by writing $s=a_1a_2\cdots\in X^\omega$.)
Then there exists a fixed integer $k$ and $x\in X$ such that, for any $n$, there are indices
$i_1<i_2<\cdots<i_n$ (these depend on $n$) with $x=a_{i_1}=a_{i_2}=\cdots=a_{i_n}$ and $i_{j+1}-i_j\le k$,
$1\le j\le n-1$.
\end{result}

\begin{proof}
We proceed by induction on $m$. The result is immediate if $m=1$, so let us
assume that $m=r+1\ge 2$ and that the result holds for lesser values of $m$. If it is \emph{not}
true that $x_{r+1}$ is absent from arbitrarily long factors of $s$, then we can take $x=x_{r+1}$
and we are finished. Otherwise, there is an infinite subset $H$ of the free semigroup on
$Y=\{x_1,\ldots,x_r\}$, each member of which occurs as a factor of $s$.

Suppose inductively that we have a finite product $B_n=b_1b_2\cdots b_n$ with $b_i\in Y$
which is a left factor of infinitely many words of $H$ where we begin the induction
at $n=0$ by taking $B_0$ to be the empty word. Since there are infinitely many such
words and only finitely many choices for the $(n+1)$st letter of each word, we may
extend $B_n$ to form a word $B_{n+1}$ which is a left factor of infinitely many words of $H$,
and thus define the sequence $t\in Y^\omega$, the left factors of which are precisely the $B_n$
$n=1,2,\ldots$. By the inductive hypothesis, there exists $x\in Y$ and an integer $k$ such
that for any $n$ there are integers $i_1<i_2<\cdots<i_n$ with $x=b_{i_1}=b_{i_2}=\cdots=b_{i_n}$
and $i_{j+1}-i_j\le k$, $1\le j\le n-1$. But every left factor of $t$ is a left factor of words of
$H$, which are in turn factors of $s$. It follows that every left factor of $t$, and hence every
factor of $t$, is a factor of $s$ also. Hence the factor $b_{i_1}\cdots b_{i_2}\cdots\cdots b_{i_n}$ is a required
factor of $s$ to complete the proof.
\end{proof}
% --- offprint page 6 ---
The procedure for constructing the sequence $t$ is a standard one, used a number of
times in the Brown paper, and to save repetition, he calls it the construction of $t$ from $H$
\emph{in the regular way}. The argument demonstrates the principle that, given an infinite set
$H$, and a sequence of colourings $r_1,r_2,\ldots$ (meaning that each colouring $r_i$ is a mapping
of $H$ onto some finite set), one can extract an infinite sequence $t=b_1,b_2,\ldots$, from
$H$ such that, $r_i(b_j)=r_i(b_k)$ $\forall j,k\ge i$. We shall use this principle again in our proof
of Reiterman's Theorem in Section~3. The formal enunciation of this dates back to
Rado~\cite{r49}.

The proof of Lemma~\ref{lem:1.6} has some subtlety. The argument does not gather any
information about the value of the bound $k$, or of the first index $i_1$. Moreover, the result
is similar to the Van der Waerden Theorem on arithmetic sequences which says that
for any positive integer $n$ and any $m$-colouring of $N$ there exists an integer $w$ such that
$[w]$ contains a monochromatic arithmetic sequence of length $n$. In other words, Van
der Waerden's Theorem allows us to replace the inequality in the previous lemma by
equality, but at the cost of allowing the integer $k$ to become dependent on the value of
$n$. Van der Waerden's Theorem is difficult to prove, and the values for $w=w(n,m)$
are very large. In fact no `reasonable' upper bounds for $w(n,2)$ are known~\cite{r21}.

A recent paper of Fouche~\cite{r19} on so-called complete factorizations of free semigroups
interprets some classical results of Ramsey Theory, including Van der Waerden's
Theorem, in this new context. Another recent contribution is that of Bergelson
and Hindman~\cite{r9} in which Van der Waerden's Theorem is generalized by placing
the question in the context of products in semigroups. Another result in similar vein
to Lemma~\ref{lem:1.5} is to be found in~\cite{r20}: if $S$ is a finite semigroup then any product
$A=a_1a_2\cdots a_k$ where $k=|S|-|E|+1$ contains a subword, (by which we mean a
product formed from $A$ by deletion of some of the $a_i$), which is idempotent.

\begin{result}[Brown--Justin Lemma]\label{lem:1.7}
Let $s=a_1,a_2,\ldots$ be an infinite sequence drawn from a
finite semigroup $S$. Then there is a fixed integer $k$ and fixed idempotent $e\in\E(S)$ such
that, for any $n$ there exist indices $i_1<i_2<\cdots<i_{n+1}$ with $i_{j+1}-i_j\le k$ $\forall 1\le j\le n$
and all products $a_{i_j}a_{i_j+1}\cdots a_{i_{j+1}-1}$ equal $e$.
\end{result}

\begin{proof}
The case where $|S|=1$ is clear, so let us suppose that $|S|\ge 2$ and proceed
by induction on $|S|$. For the given value of $|S|$ we proceed by induction on $p$, the
cardinality of the generating set $A$ of distinct generators $a_i$ in $s$. If $p=1$ we take $k$
to be the least idempotent power of $a$, where $a$ is the unique member of $A$. Let us
assume the result for $p=r$ and suppose that $p=r+1$. Let $a\in A$ be fixed. If $a$ is
absent from arbitrarily long factors of $s$, then, constructing in the regular way a new
sequence from this set of factors, and arguing as in Lemma~\ref{lem:1.6}, the result follows by
the inductive hypothesis on $p$. Otherwise we may assume that there is an integer $m$
and integers $i_1,i_2,\ldots$ such that $a=a_{i_1}=a_{i_2}=\cdots$ and $0<i_{j+1}-i_j\le m$ for
$j=1,2,\ldots$. There is no loss in assuming that $i_1=1$.

Next we take a new finite generating set $B=\{a_{i_j}a_{i_j+1}\cdots a_{i_{j+1}-1}\mid j=1,2,\ldots\}$
and regard $s$ as a sequence in $B^\omega$. If $|aS|<|S|$ we may apply the inductive hypothesis
to infer the required conclusion of the lemma (if the length of the factorizations of the
% --- offprint page 7 ---
idempotents in the generating set $B$ is bounded above by $k$, then $mk$ is an upper bound
for their lengths as products of the set $A$).

Thus we may assume that $|aS|=|S|$, and similarly that $|S|=|Sa|$, for all $a\in A$
(since the fixed element $a$ was an arbitrary member of $A$). Since $|S|$ is finite, this
amounts to saying that $S$ is a (finite) group.

Consider the sequence $t=q_1,q_2,\ldots$ where $q_i=a_1a_2\cdots a_{i-1}$. Applying Lemma~\ref{lem:1.6}
yields an integer $k$ such that for any $n$ there are indices $i_1<i_2<\cdots<i_{n+1}$ with
$q_{i_1}=q_{i_2}=\cdots=q_{i_{n+1}}=q$ say, and $i_{j+1}-i_j\le k$ for $j=1,2,\ldots,n$. It follows
from this that $a_{i_j}a_{i_j+1}\cdots a_{i_{j+1}-1}$ is the identity of the group $S$ for each $j=1,2,\ldots n$,
which is the conclusion we seek.
\end{proof}

As a consequence Brown proved the next theorem (\cite{r10}, \cite{r12}) which he also noted
holds if we replace local finiteness by local nilpotency.

\begin{result}[Theorem]\label{thm:1.8}
Let $\phi\colon S\to T$ be a surjective homomorphism from a semigroup $S$
onto a locally finite semigroup $T$ such that $e\phi^{-1}$ is a locally finite subsemigroup of $S$
for each $e\in\E(T)$. Then $S$ is locally finite.
\end{result}

\begin{proof}
First we show that it suffices to consider the case where $T$ is finite. Suppose
that the theorem holds in this case. Let $X$ be a finite subset of $S$. We need to show that
$\langle X\rangle$, the subsemigroup of $S$ generated by $X$, is also finite. Since $T$ is locally finite,
$T'=\langle X\phi\rangle$ is a finite subsemigroup of $T$. Restricting $\phi$ to $T'\phi^{-1}$ yields a surjective
homomorphism (with the required properties) of $T'\phi^{-1}$ onto the finite semigroup $T'$.
By our assumption, $T'\phi^{-1}$ is locally finite, and so, since $X\subset T'\phi^{-1}$, $\langle X\rangle$ is finite, as
required.\hfill$\square$

Henceforth, we take $T$ to be finite, and let $A=\{a_1,\ldots,a_m\}$ denote a finite subset
of $S$, and $\langle A\rangle$ the subsemigroup of $S$ generated by $A$. To show that $\langle A\rangle$ is finite, it
is enough to show that any sufficiently long product in $\langle A\rangle$ is equal to some shorter
product in $\langle A\rangle$. If this were false it would be possible to construct, in the regular way, a
sequence $s=a_1a_2\cdots\in A^\omega$ no left factor of which could be represented as a member
of $\langle A\rangle$ by a shorter product. Taking the sequence $s\phi=:a_1\phi a_2\phi\cdots$ and applying
the previous lemma would yield a fixed bound $k$ and a fixed idempotent $e\in\E(T)$
such that, for any chosen $n$, there exist $n$ consecutive factors $e_1,e_2,\ldots,e_n$ of $s$ with
$e_i\phi=e$ for $i=1,2,\ldots,n$ and with $|e_i|$ bounded by $k$. The products $e_i$ would then
be members of the locally finite semigroup $e\phi^{-1}$. Since each $e_i$ is a member of the
finite set $A^{[k]}$ of products of $k$ or fewer members of $A$, there are only finitely many
possibilities for the elements $e_1,\ldots,e_n$, and so $e_1\cdots e_n$ always belongs to the finite
subsemigroup of $e\phi^{-1}$ generated by $A^{[k]}\cap e\phi^{-1}$ no matter how large is $n$. Thus if
$n$ is sufficiently large some factor $e_1e_2\cdots e_n$ can be contracted to a shorter product.
This completes the proof.
\end{proof}

One consequence of Theorem~\ref{thm:1.8} is that any finitely generated band $B$ is locally
finite, as the greatest semilattice congruence $\eta$ on $B$ is such that $a\eta$ ($a\in B$) is a
rectangular band, and both the classes of semilattices, and rectangular bands are easily
% --- offprint page 8 ---
seen to be locally finite. This classic result of Green and Rees~\cite{r22} is also a corollary
of our closing application of Ramsey's Theorem in this section which involves the use
of a theorem of Hotzel~\cite{r34}.

\begin{result}[Theorem]\label{thm:1.9}
A finitely generated semigroup $S$ is finite if and only if all subgroups
of $S$ are finite and $S$ satisfies $\min_R$, the minimum condition on principal right ideals.
\end{result}

In~\cite{r55} Simon used this together with Ramsey to prove two other characterizations
of the class of finite semigroups within the class of finitely generated semigroups. A
semigroup $S$ is \emph{strongly $n$-periodic} if for every sequence $a_1,a_2,\ldots,a_n$ of $n$ elements
of $S$ there exists an idempotent $e$ and indices $k,l$ with $1\le k\le l\le n$ such that
$a_ka_{k+1}\cdots a_l=e$. We say that $S$ is \emph{strongly periodic} if $S$ is strongly $n$-periodic for
some positive integer $n$.

The values of $k$ and of $l$ in the preceding definition depend on the sequence under
consideration, although the number $n$ depends only on $S$. A weaker condition, which
we shall here call \emph{sequential periodicity} arises if we allow the value of $n$ to also
depend on the sequence in question: in other words, $S$ is \emph{sequentially periodic} if
every sequence $s$ drawn from $S$ has some factor which is idempotent. An example
of a sequentially periodic semigroup that is not strongly periodic is the following.
Let $X=\{x_1,x_2,\ldots\}$ be an infinite countable set, let $F_X$ be the corresponding free
semigroup, and write $|w|$ for the length of a word $w\in F_X$. Let $\rho$ be the congruence on
$F_X$ generated by the relations $\{x_nw=0 \text{ where } |w|\ge n\}$. (Note that a relation of the
type $v=0$ means that $vy=yv=v$ $\forall y\in F_X$.) Put $S=F_X/\rho$. Then $S$ is sequentially
periodic, as for any sequence $a_1,a_2,\ldots$ in $S$ we have $a_1a_2\cdots a_{n+1}=0$, where $x_n$ is the
first letter of some word in $F_X$ representing $a_1$ in $S$. However $S$ is not strongly periodic
because, given any positive integer $n$, no factor of the word $x_nx_{n+1}\cdots x_{2n-1}$ admits
any non-trivial $\rho$-transition; in particular $x_kx_{k+1}\cdots x_l\notin\E(S)$ for $n\le k\le l\le 2n-1$.
As we shall see below, the conditions of strong periodicity and of sequential periodicity
coincide for finitely generated semigroups.

\begin{result}[Theorem]\label{thm:1.10}
Let $S$ be a semigroup generated by some finite set $X$. The following
are equivalent:
\begin{enumerate}
\item[(1)] $S$ is finite;
\item[(2)] $S$ has only a finite number of non-idempotents;
\item[(3)] $S$ is strongly periodic;
\item[(4)] $S$ is sequentially periodic.
\end{enumerate}
\end{result}

\begin{proof}
Certainly (1) implies (2), and (3) implies (4). The proof that (2) implies (3)
uses Ramsey's Theorem, while the proof that (4) implies (1) uses Hotzel's Theorem.

(2) implies (3). Let $r=|S\setminus\E(S)|$, and put $n=R(3,r)$. Let $a_1,a_2,\ldots,a_n\in S$
and suppose that no product $a_ka_{k+1}\cdots a_l\in\E(S)$ $(1\le k\le l\le n)$. Label the
vertices of the complete graph $K_n$ with $1,2,\ldots,n$, and label the edge from $i$ to $j$
$(i<j)$ by $a_ia_{i+1}\cdots a_{j-1}$. This gives an $r$-colouring of the graph, and so there
% --- offprint page 9 ---
exists a monochromatic triangle with vertices $i,j,k$ say of $K_n$, yielding as before that
$a_ia_{i+1}\cdots a_{j-1}\in\E(S)$, a contradiction. It follows that $S$ is strongly periodic.

(4) implies (1). We show that in the presence of condition (4) the hypotheses of
Theorem~\ref{thm:1.9} apply. Let $G$ be a subgroup of $S$ with identity $e$, and let $a_1,a_2,\ldots$
be an infinite sequence drawn from $G$. Applying sequential periodicity to the sequence
$a_1^{-1}a_2,a_2^{-1}a_3,\ldots$ we infer that for some $i<j$, $a_i^{-1}a_{i+1}a_{i+1}^{-1}a_{i+2}\cdots a_{j-1}^{-1}a_j=
a_i^{-1}a_j=e$; that is to say, $a_i=a_j$. We conclude that it is impossible to write down a
sequence consisting of infinitely many distinct members of $G$, whence $G$ is finite.

Finally, suppose that we have a strictly descending chain of principal right ideals
in $S$: $a_0S^1\supset a_1S^1\supset\cdots\supset a_iS^1\supset\cdots$. (We use the symbols $\supset,\subset$ in the sense of
strict containment.) Factorize each $a_i$ as $a_{i-1}b_i$ where $b_i\in S$, and further, factor each
$b_i$ as $s_ix_it_i$ where $s_i,t_i\in S^1$, $x_i\in X$, and
\[
a_{i-1}S^1=a_{i-1}s_iS^1\supset a_{i-1}s_ix_iS^1\supseteq a_{i-1}s_ix_it_iS^1=a_iS^1.
\]
Then, since $X$ is finite, some $x\in X$ occurs infinitely often in the preceding factorizations,
yielding a sequence of indices, $1\le i_1<i_2<\cdots$ such that $x=x_{i_1}=x_{i_2}=\cdots$.

Now put $u_0=a_{i_1-1}s_{i_1}$ and $u_j=t_{i_j}b_{i_j+1}\cdots b_{i_{j+1}-1}s_{i_{j+1}}$ for $j=1,2,\ldots$. Then
we have
\[
u_0xu_1\cdots xu_jS^1\supset u_0xu_1\cdots xu_jxS^1
\]
for all $j\ge 1$. By sequential periodicity applied to the sequence $xu_1,xu_2,\ldots$ there
exist indices $k\le l$ such that $e=xu_kxu_{k+1}\cdots xu_l=e^2$. But then
\[
xu_k\cdots xu_lS^1=xu_k\cdots xu_lxS^1,
\]
which then yields the contradiction that $u_0xu_1\cdots xu_lS^1=u_0xu_1\cdots xu_lxS^1$. This
completes the proof.
\end{proof}

\medskip\noindent\textbf{Remark.} The original proof of Simon does not include condition (4) above. We could
also show that (4) implies (3) by way of the contrapositive: if $S$ were not strongly
periodic we could construct, in the regular way, a sequence which violated sequential
periodicity.

\section{The finite basis property for semigroup identities}

If $X$ is a countable set and $p,q\in F_X$, the free semigroup on $X$, we say that a semigroup
$S$ satisfies the identity $p=q$ if $p\phi=q\phi$ for every homomorphism $\phi\colon F_X\to S$.
Informally, we regard the members of $X$ as variables, and we require that the words
$p$ and $q$ give rise to equal members of $S$ for every possible assignment of values of $S$
to the variables. A class of semigroups is called a \emph{variety}, or an \emph{equational class}, if it
consists of exactly all those semigroups satisfying some (possibly infinite) collection
of identities $p_1=q_1,p_2=q_2,\ldots$, and we call such a list a \emph{basis} of the variety
% --- offprint page 10 ---
$\V$ and write $\V=[p_1=q_1,p_2=q_2,\ldots]$. For example, the variety of rectangular
bands is given by $[x=x^2,xyz=xz]=[x=xyx]$; that the equations of the
first basis are a consequence of the second is seen as follows. Replacing $y$ by $x$ in
$x=xyx$ yields $x=x^3$, which in turn implies $x^2=x^4$. However, replacing $y$ by
$x^2$ gives $x=x^4$, whence we see that any semigroup satisfying $x=xyx$ is a band.
But then, since $y=y(xz)y$ is a consequence of the identity $x=xyx$ we obtain
$xz=(xyx)(zyz)=x(yxzy)z=xyz$, as claimed.

For a class $K$ of semigroups, or indeed, of algebras in general, denote the classes
of homomorphic images, subalgebras, and direct products of members of $K$ by $\mathrm{H}(K)$,
$\mathrm{S}(K)$, and $\mathrm{P}(K)$ respectively. By Birkhoff's Theorem, a class $K$ forms a variety if
and only if $K=\mathrm{HSP}(K)$.

A semigroup variety $\V$ is called \emph{finitely based} if $\V$ admits some finite basis of
identities, and we shall say that a semigroup identity has the \emph{finite basis property}
(FBP) if every variety admitting it is finitely based. The classic result in this topic
is that the identity $xy=yx$ has the FBP \cite[Theorem~9]{r45}. In this section we
shall characterize those permutation identities, that is those identities of the form
$x_1x_2\cdots x_n=x_{1\pi}x_{2\pi}\cdots x_{n\pi}$, where $\pi$ is a permutation of $[n]$, which have the FBP.

Observe that any given basis $P$ of a finitely based variety $\V$ must contain a finite
basis $Q$, because each of the identities in any given finite basis $F$ of $\V$ must each be
derivable from a finite set of identities of the given basis $P$; the subset of all identities
of $P$ used to derive all those of $F$ will then be a required finite basis $Q$.

The \emph{content} of a word $p\in F_X$ is the set of letters that occur in $p$. We write the
number of occurrences of a letter $x$ in $p$ as $|p|_x$, and we write $|p|$ for the length of
$p$. It is easy to see that any identity $p=q$ is a consequence of $xy=yx$ if and
only if it is \emph{balanced}, meaning that for every $x\in X$, $|p|_x=|q|_x$. By the \emph{length} of
a balanced identity $p=q$ we mean the common length of the words $p$ and $q$. A
variety $\V$ is called \emph{uniformly periodic} if it admits an identity of the form $x^m=x^{m+n}$,
for some $m,n\in N$. If $|p|\ne|q|$, then the identity $p=q$ has as a consequence
the identity $x^{|p|}=x^{|q|}$, and so any variety admitting $p=q$ as one of its identities
is uniformly periodic. Moreover, any identity $p=q$ which is not balanced implies
uniform periodicity as, if $|p|_x\ne|q|_x$, we may replace $x$ by $x^2$ throughout yielding
a consequential identity $p'=q'$, say. Since at least one of the statements $|p|\ne|q|$
or $|p'|\ne|q'|$ is now true, it follows from our previous observation that the variety
$[p=q]$ is uniformly periodic. In conclusion we have a dichotomy: a variety $\V$ is
either \emph{balanced}, meaning that $[xy=yx]\subseteq\V$, or $\V$ is \emph{uniformly periodic}, meaning
that every $S\in\V$ satisfies a single identity of the form $x^m=x^{m+n}$.

\begin{resultup}[Example \textmd{(\cite{r45}, Theorem 2)}]\label{ex:2.1}
The variety
\[
\V=[xyzw=xzyw,\ yx^ky=xyx^{k-2}yx,\ k=2,3,\ldots]
\]
is not finitely based.
\end{resultup}

\begin{proof}
We need only show that no initial sequence of these identities is a basis for
$\V$. Consider such an initial sequence $E_0$, and let $n$ be the greatest of all exponents
% --- end of offprint page 10 ---
% --- offprint page 11 ---
appearing in $E_0$. Then the identity $yx^{n!+1}y=xyx^{n!-1}yx$ is not a consequence of
the identities of $E_0$. (Here we use a fact that first appears in Euclid's proof of the
infinitude of primes: none of the numbers $2,3,\ldots,n$ divide $n!+1$. Hence we cannot
alter the word $yx^{n!+1}y$ through the use of any of the identities of $E_0$.) This completes
the proof.
\end{proof}

It follows that a permutation identity has the FBP only if it is not a consequence
of the \emph{normal identity}, $xyzw=xzyw$, that is, only if it has the form $x_1x_2\cdots x_n=
x_{1\pi}x_{2\pi}\cdots x_{n\pi}$, where $\pi$ is a permutation of $[n]$ such that either $1\pi\ne1$ or $n\pi\ne n$.
We shall prove that this necessary condition is also sufficient.

The next result allows us to restrict our attention to balanced varieties, while the
succeeding one circumvents the difficulties that arise when dealing with arbitrary
permutation identities.

\begin{result}[Theorem \textmd{(\cite{r45}, Theorem 22)}]\label{thm:2.2}
All uniformly periodic varieties admitting a non-trivial
permutation identity are finitely based.
\end{result}

\begin{result}[Theorem \textmd{(\cite{r40}, Proposition 3.1(ii))}]\label{thm:2.3}
Every permutation identity of the form
$x_1x_2\cdots x_n=x_{1\pi}x_{2\pi}\cdots x_{n\pi}$ where $n\pi\ne n$ implies the identity $x_1x_2\cdots x_nxy=
x_1x_2\cdots x_nyx$.
\end{result}

\begin{proof}
We may write $n$ as $(i-1)\pi$ for some $i\in\{2,3,\ldots,n\}$. We then have:
\begin{align*}
x_1x_2\cdots(x_nxy) &= x_{1\pi}x_{2\pi}\cdots(x_nxy)x_{i\pi}\cdots x_{n\pi}\\
&= x_{1\pi}x_{2\pi}\cdots(x_nx)(yx_{i\pi})\cdots x_{n\pi}\\
&= x_1x_2\cdots(yx_{i\pi})\cdots(x_nx)=[x_1x_2\cdots(yx_{i\pi})\cdots x_n]x\\
&= [x_{1\pi}x_{2\pi}\cdots x_n(yx_{i\pi})\cdots x_{n\pi}]x\\
&= [x_{1\pi}x_{2\pi}\cdots(x_ny)x_{i\pi}\cdots x_{n\pi}]x\\
&= [x_1x_2\cdots(x_ny)]x=x_1x_2\cdots x_nyx,
\end{align*}
as required.
\end{proof}

\begin{result}[Theorem]\label{thm:2.4}
A permutation identity $\phi\colon x_1x_2\cdots x_n=x_{1\pi}x_{2\pi}\cdots x_{n\pi}$ has the FBP
if and only if $1\pi\ne1$ or $n\pi\ne n$.
\end{result}

\begin{proof}
It remains to prove the sufficiency of the condition and, by symmetry, it is
enough to consider the case where $n\pi\ne n$.

Suppose to the contrary that there exists a permutation identity $\phi$ such that $n\pi\ne n$
yet $\phi$ does not possess the FBP. Then there exists an infinite sequence of balanced
identities, $\phi,\phi_1,\phi_2,\ldots$, such that $\phi_k$ is not a consequence of its predecessors in the
sequence ($k=1,2,\ldots$). By Theorem~\ref{thm:2.3} we may replace $\phi$ by $\phi_0\colon x_1x_2\cdots x_nxy=
x_1x_2\cdots x_nyx$ and the previous statement remains true.

% --- offprint page 12 ---
Since there are, up to the naming of variables, only finitely many distinct balanced
identities of length less than or equal to $n$, we may, without loss, assume that $|\phi_i|>n$
for all $i=0,1,\ldots$, and so write $\phi_i$ in the form $\phi_i\colon p_if_i=q_ig_i$, where $|p_i|=|q_i|=n$
and $|f_i|=|g_i|\ge1$ $\forall i=1,2,\ldots$.

Let $\phi_i'$ be the identity $p_if_i'=q_ig_i'$ where $f_i=f_i'$ and $g_i=g_i'$ are balanced
identities. Then $\phi_i'$ is a consequence of the conjunction of $\phi_0$ and $\phi_i$. This allows us
to replace $\phi_i$ by $\phi_i'$ in the list $\phi_0,\phi_1,\ldots$, and still maintain a sequence of balanced
identities of length greater than $n$, no one of which is a consequence of its predecessors.
In the course of the proof we shall rearrange the $\phi_i$ in this fashion without further
comment, and without changing the name of the identity $\phi_i$.

There are only finitely many possibilities for $|C(p_i)|$, $|C(q_i)|$, and $|C(p_i)\cap C(q_i)|$.
Therefore, by passing to a suitable subsequence, we may assume that each of these
three non-negative integers is independent of $i$, $i=1,2,\ldots$, and so we may take it
that $C(p_i)=\{x_1,x_2,\ldots,x_l\}$, $C(q_i)=\{x_k,x_{k+1},\ldots,x_t\}$ say, with $l\ge1$, $k\le l+1$,
for all $i=1,2,\ldots$. Moreover, since there are only finitely many words of length $n$
in a given set of variables, there are only finitely many possibilities for $p_i$ and for $q_i$.
Therefore, again passing to a suitable subsequence, we may assume that $p_i=p$, and
$q_i=q$ say, for all $i=1,2,\ldots$.

We can now write the left hand side of $\phi_i$ as $px_1^{r_1}x_2^{r_2}\cdots x_t^{r_t}x_{t+1}^{s_1}x_{t+2}^{s_2}\cdots x_{t+m}^{s_m}$
where $r_j\ge0$, $s_1\ge s_2\ge\cdots\ge s_m\ge1$ ($r_1,\ldots,r_t,s_1,\ldots,s_m$ all depending on $i$).
We associate a pair of vectors $(u_i,v_i)$ with $\phi_i$:
\[
u_i=(r_1,r_2,\ldots,r_t),\qquad v_i=(s_1,s_2,\ldots,s_m,0,0,\ldots),
\]
and define a partial order on the $\{\phi_i\}_{i\in N}$ by $\phi_i\le\phi_{i'}$ if $u_i\le u_{i'}$ and $v_i\le v_{i'}$, where
the partial order on the $u$'s and on the $v$'s is that induced by the natural lineal order on
the entries.

We now show that $\phi_i\le\phi_{i'}$ implies that $\phi_{i'}$ is a consequence of the conjunction of
$\phi_0$ together with $\phi_i$. Consider the left hand side of $\phi_{i'}$:
\[
pf_{i'}=px_1^{r_1'}x_2^{r_2'}\cdots x_t^{r_t'}x_{t+1}^{s_1'}\cdots x_{t+m'}^{s_{m'}'}
\]
and rewrite it in the form $pf_ih$ where
\[
h=x_1^{r_1'-r_1}x_2^{r_2'-r_2}\cdots x_t^{r_t'-r_t}x_{t+1}^{s_1'-s_1}\cdots x_{t+m'}^{s_{m'}'-s_{m'}},
\]
$(s_{m+1}=s_{m+2}=\cdots=s_{m'}=0)$. Applying the identity $\phi_i$ to $pf_ih$ yields $qg_ih=qg_{i'}$,
as $\phi_i$ and $\phi_{i'}$ are balanced.

Therefore, to complete the proof, it is enough to show that, given a sequence of
pairs $(u_1,v_1)$, $(u_2,v_2),\ldots,(u_r,v_r),\ldots$, where the $u_i$ and the $v_i$ are defined as before,
there exists $i<i'$ such that $u_i\le u_{i'}$ and $v_i\le v_{i'}$. Since the $u_i$'s are $t$-dimensional,
it is easy to show by induction on $t$ that the sequence of $u_i$'s contains an infinite
increasing chain. Therefore, without loss, we assume that $u_1\le u_2\le\cdots\le\allowbreak u_r\le\cdots$.
It remains to show that $v_i\le v_{i'}$ for some $i<i'$. This is a special case of the following
application of the infinite version of the Ramsey Theorem in which we call an infinite
% --- end of offprint page 12 ---
sequence $(n_s)_{s\ge0}$ over $N\cup\{0\}$ a \emph{vector} over $N^0$. We call a vector over $N^0$ \emph{decreasing}
if $n_s\ge n_t$ for all $s\le t$ ($s,t\in N$).
\end{proof}

% --- offprint page 13 ---
\begin{result}[Lemma]\label{lem:2.5}
If $S_0=(v_1,v_2,\ldots)$ is a sequence of decreasing vectors over $N^0$, then
there exists $i<i'$ such that $v_i\le v_{i'}$.
\end{result}

\begin{proof}
First, let us assume that there is a greatest positive integer $r$ which occurs among
the entries of the vectors $v_i$, and write the vector $v_i$ as $(v_{i1},v_{i2},\ldots)$. Suppose that,
contrary to the assertion of the lemma, there is no $i<i'$ such that $v_i\le v_{i'}$. Take the
complete graph $G$ on $N$ and colour the edge from $i$ to $j$ ($i<j$) by the positive integer
$k$, where $k$ is the value of the first entry in $v_i$ which exceeds the corresponding entry of
$v_j$. This assigns an $r$-colouring to the edges of $G$ which, by the infinite version of the
Ramsey Theorem, contains a copy of itself, all the edges of which are coloured $k$, say.
This corresponds to an infinite subsequence $S_1=(u_1,u_2,\ldots)$ of $S_0$ for which there
exists a sequence of positive integers, $t_1,t_2,\ldots$, such that $u_{it_i}=k>u_{(i+1)t_i}$.
However, since the vectors are decreasing, we see that $t_1>t_2>t_3>\cdots$, an
impossibility for a sequence of positive integers. This contradiction completes the
proof in the case where the upper bound $r$ exists.

Suppose now that there is no upper bound on the entries of the vectors $v_i$. Let
$m\ge0$ be the minimum value of all the entries of $S_0$ and, by deleting some initial
subsequence of $S_0$ if necessary, we may assume that $m$ is the minimum entry of $v_1$,
which first occurs at $v_{1t}$ say. Let $i\ge2$. Since $v_1\not\le v_i$ there exists $j\le t-1$ such
that $v_{1j}>v_{ij}$. Since there are only finitely many possibilities for $j$ we may draw
an infinite subsequence $S_1=(u_1,u_2,\ldots)$ from $S_0$ such that for some fixed positive
integer $j$, $u_1=v_1$ and $u_{1j}>u_{ij}$ $\forall i\ge2$. Let $k$ denote the value $u_{1j}$. For each $u_i$
we introduce $u_i'=(u_{i1},u_{i2},\ldots,u_{ij})$ and $u_i''=(u_{i,j+1},u_{i,j+2},\ldots)$. By induction
on $j$, one can construct an infinite subsequence $S_2=(w_1,w_2,\ldots)$ of $S_1$ such that
$w_1'\le w_2'\le\cdots$. The sequence $w_1'',w_2'',\ldots$ is an infinite sequence of decreasing
vectors the entries of which are bounded above by $k$. Hence, by the first part of the
proof, there exists $i<i'$ such that $w_i''\le w_{i'}''$. However, $w_i'\le w_{i'}'$ and $w_i''\le w_{i'}''$
together are equivalent to $w_i\le w_{i'}$, thus completing the proof.
\end{proof}

The above proof is essentially that in~\cite{r26}. In~\cite{r1} A.~Aizenstat determined all
identities with the FBP amongst the class of all identities $\phi$ for which each variable
appears at most once on each side of $\phi$. (The permutation identities are exactly those
identities for which each variable appears exactly once on each side.) A great deal
of research has gone into the general question of finding all identities with the FBP.
The problem has not been completely solved: in particular the identity $xy=xy^2$
remains a stumbling block. References include Pollak~\cite{r47}, Pollak and Volkov~\cite{r48},
Sapir~\cite{r51}, and Sapir and Volkov~\cite{r52}.

% --- offprint page 14 ---
\section{Pseudovarieties and Reiterman's Theorem}

The theory of pseudovarieties has its origins firmly rooted in automata and language
theory. Although we shall present a purely algebraic development here, an historical
digression, in which I will describe (without proofs) how this connection comes about,
will serve to motivate the topic.

Let $A^*$ be the free monoid on the finite \emph{alphabet} $A=\{a_1,a_2,\ldots,a_n\}$. A subset
$L$ of $A^*$ is called a \emph{language}, and we say that $L$ is \emph{recognized} by a monoid $M$ if there
exists a homomorphism $\phi\colon A^*\to M$ and a subset $P$ of $M$ such that $L=P\phi^{-1}$. The
image $M\phi$ of $\phi$ is a submonoid of $M$, (which also recognizes $L$), that is isomorphic
to $A^*/\rho$, where $\rho=\phi\circ\phi^{-1}$. By definition, $\rho$ \emph{saturates} $L$, meaning that each $\rho$-class
lies entirely within $L$ or within $A^*\setminus L$. Hence $\rho\subseteq{\sim}$, where $\sim$ is the largest
congruence that saturates $L$, known as the \emph{syntactic congruence} of $L$: $u\sim v$ if and
only if $(\forall x,y\in A^*)(xuy\in L\Leftrightarrow xvy\in L)$. The monoid $A^*/{\sim}$ is known as the
\emph{syntactic monoid} $M(L)$ of $L$, and the foregoing serves to show that $M(L)$ \emph{divides}
any monoid $M$ that recognizes $L$, meaning that $M(L)$ is a homomorphic image of a
submonoid of $M$. It is an easy exercise to show that, conversely, if $M(L)$ divides a
monoid $N$, then $N$ recognizes $L$. In particular, this is true of $M(L)$ itself. We say that
$L$ is \emph{recognizable} if $L$ can be recognized by some finite monoid.

The notion of recognizable language can equally be formulated in terms of automata.
An automaton is a finite graph one of whose vertices (known as \emph{states}) is
designated the \emph{initial state}, and some states are called \emph{terminal} or \emph{accepting} states.
The letters of the alphabet $A$ (and by a natural extension, the words of $A^*$ also) act on
the automaton, sending it from one state to another. The language, $L$, of an automaton,
is the set of words in $A^*$, each of which sends the automaton from its initial state to
some terminal state. We say that the automaton \emph{recognizes} $L$. Each $a\in A$ defines a
transformation of the state set $S$ of the automaton. The monoid $M$ generated by this
collection of transformations is the \emph{transition monoid} of the automaton. It can readily
be verified that $L$ can be recognized by its transition monoid (take $\phi\colon A^*\to M$ to
be the natural homomorphism; then $L=P\phi^{-1}$ where $P=L\phi$). There is a unique
\emph{minimal automaton}, $\mathcal{A}$, for a recognizable language $L$, meaning that each state of
$\mathcal{A}$ is \emph{accessible} from the initial state, and that $\mathcal{A}$ can be constructed from any other
accessible automaton $\mathcal{B}$ recognizing $L$ by identifying two states $p$ and $q$ of $\mathcal{B}$ if the
words which take $p$ to any terminal state exactly match those which do the same for
$q$. The transition monoid of the minimal automaton is the syntactic monoid, $M(L)$,
defined above. Indeed $\mathcal{A}$ can be constructed in a manner akin to the construction
of $M(L)$ as follows. Let $\rho$ be the maximum right congruence saturating $L$, that is
$(u,v)\in\rho$ if and only if $(\forall x\in A^*)((ux\in L)\Leftrightarrow(vx\in L))$. The states of $\mathcal{A}$
correspond to the $\rho$ classes, with the initial state being the class of the empty word,
1, and the terminal states are the $\rho$-classes (wholly) contained in $L$. Define the action
of $a\in A$ by $[u]\cdot a=[ua]$, where $[u]$ denotes the $\rho$-class of $u\in A^*$. This finite
automaton is then the minimal automaton which recognizes $L$.
% --- end of offprint page 14 ---

% --- offprint page 15 ---
Another impetus to this theory comes via the celebrated theorem of Kleene, which
states that the class of recognizable languages coincides with the class of \emph{rational}
languages, which is the smallest collection of languages that contains all the finite
ones, and is closed under boolean operations (intersection, union, and complementation),
set products, and the \emph{star operation}: $L^*$ is the submonoid of $A^*$ generated by
$L$. (References~\cite{r36} or~\cite{r41}). A third direction is provided by the theory of formal
grammars, for recognizable languages are exactly the languages of the so-called \emph{right
linear grammars}~\cite{r41}, and yet another comes from the new and exciting subject of
automatic groups~\cite{r18}. This all presents a rich theory, and a natural hope from an
algebraic viewpoint would be a fruitful classification of recognizable languages through
properties of their syntactic monoids. There now arises a question of approach. We
cannot simply regard $L$ and $M(L)$ as equivalent. After all, the transition monoid of an
automaton `forgets' about its designated initial and terminal states, so cannot expect to
capture all information about $L$. Indeed, different languages may share the same
syntactic monoid, and not every monoid arises as the syntactic monoid of a language (see,
for instance,~\cite{r41}). The most successful instrument of investigation so far has been
provided by the Variety Theorem of Eilenberg and Schutzenberger, which establishes a
natural bijection between certain classes of finite monoids, known as pseudovarieties,
and so-called varieties (or streams) of rational languages. This theorem, published in
1976, provided a bridge linking algebraic semigroups and language theory which has
carried a thriving traffic ever since.

A \emph{variety} of rational languages is a collection of languages closed under boolean
operations, inverse images of homomorphisms between free monoids, and left and
right quotients (the \emph{left quotient} $a^{-1}L=\{u\in A^*: au\in L\}$). The collection of all
syntactic monoids of a variety of languages form a \emph{pseudovariety} of monoids, that is
a class $K$ such that $\mathrm{H}(K),\mathrm{S}(K),\mathrm{P}_f(K)\subseteq K$, where $\mathrm{P}_f(K)$ denotes the class of all
direct products of finitely many members of $K$. In other words, a pseudovariety of
monoids is a class of finite monoids closed under division, and finite direct products.
We have already seen how the division operation manifests itself, as the monoids
recognizing a language $L$ are exactly those which share $M(L)$ as a common divisor.
Direct products arise because, for any two languages, $L_1$ and $L_2$, $M(L_1\cap L_2)$ divides
$M(L_1)\times M(L_2)$ (as does $M(L_1\cup L_2)$, as the syntactic monoid of a language and its
complement are easily seen to be equal, whence this follows from De Morgan's Law).
Moreover, many interesting classes of finite monoids are pseudovarieties: groups,
nilpotent monoids, $\Rc$-trivial monoids, $\mathcal{J}$-trivial monoids, and $\mathcal{H}$-trivial monoids, to
name but a few, and to each corresponds a language variety.

A deep result of Simon~\cite{r54} identifies the language variety of the $\mathcal{J}$-trivial monoids
(monoids, the members of which can be distinguished by their principal ideals) as
the class of all so-called \emph{piecewise testable} languages, that is, languages, the word
membership of which can be tested by inspection of subwords of length no greater
than some fixed value $n$. (For an alternative algebraic proof, see~\cite{r56}.) A finite monoid
has a trivial $\mathcal{H}$-relation if and only if it is \emph{aperiodic}, meaning that all of its subgroups
are trivial. A classic result in the field is that of Schutzenberger~\cite{r53}, which says
% --- offprint page 16 ---
that the pseudovariety of all aperiodic monoids corresponds to the variety of \emph{star-free}
languages, that is, those rational languages which can be constructed from the
alphabet $A$ without recourse to Kleene's star operation. A striking result of Ash~\cite{r6} is
the proof that the pseudovariety generated by inverse monoids is the pseudovariety of
all monoids, the idempotents of which form a semilattice (containment in one direction
is clear). The proof crucially invokes Ramsey's Theorem through Lemma~\ref{lem:1.5} above.

Ash has also used Ramsey's Theorem in his proof of the Rhodes' Type~II Conjecture~\cite{r8},
a deep question which had vexed leading researchers in the field for some
years, the solution of which was the highlight of the conference in honour of
Professor G.\,B.~Preston held at Monash University in July 1990. The Proceedings of
that conference have an outline of the proof by Ash~\cite{r7}, together with an article by
Margolis~\cite{r43} detailing its consequences, one of which is the earlier result of Ash
on pseudovarieties. The problem which had been the obstacle to progress was the
characterization of the elements of a finite monoid $M$ that are related to the identity
in every relational morphism with a finite group. (A \emph{relational morphism} $\tau\colon S\to T$
between two semigroups $S$ and $T$ is a relation which satisfies (i) $a\tau\ne\emptyset$ $\forall a\in S$ and
(ii) $(a\tau)(b\tau)\subseteq(ab)\tau$ $\forall a,b\in S$.) As conjectured by Rhodes, Ash proved that they
form the smallest submonoid $K$ of $M$ closed under \emph{weak conjugation}, meaning that if
$yzy=y$ or $zyz=z$ then $yKz\subseteq K$. The application of Ramsey's Theorem employed
in the proof is a corollary of Lemma~\ref{lem:1.5} which can be formulated as follows. Let $M$ be
a finite monoid generated by a set $A=\{a_1,a_2,\ldots,a_n\}$. Then there exists an integer
$K$ such that any product $P=a_1a_2\cdots a_t\in A^*$ has a factorization $u_1u_2\cdots u_k$ in $A^*$
such that $k\le K$ and that, regarded as members of $M$, each $u_i\in A\cup\E(M)$. A suitable
value of $K$ is $R(3,r)-1$, where $r=|A\cup\E(M)|$, for let $P$ be as above and suppose
that $u_1u_2\cdots u_m$ is a factorization of $P$ in $A^*$ such that $m$ is minimal with respect to
the property that each $u_i\in A\cup\E(M)$. Then $m\le K$ for otherwise, by Ramsey's
Theorem, there would exist two successive factors of $P$ with the same idempotent
value in $M$, which could be combined to reduce the length $m$ of the factorization to
$m-1$.

A unifying feature of the results of Ash and Simon on pseudovarieties is that each
identifies the pseudovariety generated by a certain concrete class of monoids of
relations: the class of symmetric inverse monoids in the case of Ash, (the members of
which are partial one-to-one mappings), and the class of monoids of all reflexive
relations on a finite set in the case of Simon's result or, alternatively, the class of monoids
of all order-preserving and decreasing mappings on a finite chain (see~\cite{r46}). The
class of all $\Rc$-trivial monoids (monoids, the members of which can be distinguished
by their principal right ideals) is generated as a pseudovariety by the monoids of all
order-preserving and decreasing partial mappings on a chain~\cite{r32}. There is however,
as yet, no corresponding result for the pseudovariety of aperiodics.

Entire books have now been written on finite semigroups from the pseudovariety
viewpoint (see~\cite{r2},~\cite{r46}). The introduction below however, following Ash~\cite{r5}, shows
that the notion arises naturally from the concept of generalized variety, an idea which
extends the ordinary notion of variety in universal algebra.

% --- offprint page 17 ---
In the following discussion $K$ will denote a class of algebras, all of the same finite
similarity type (that is, the type involves only finitely many operations, each of which
has finite arity). Although we shall be primarily interested in semigroups, and all
examples will be taken from there, there is nothing to be gained by insisting that the
symbol $K$ stands for a class of semigroups, (although no harm is done by thinking in
such terms).

In addition to the operations $\mathrm{H}(K)$, $\mathrm{S}(K)$, $\mathrm{P}(K)$, $\mathrm{P}_f(K)$ already introduced, we
shall also use $\mathrm{Pow}(K)$, which will denote the classes of direct powers of members of
$K$. Let $E$ denote the set of all identities of the type of $K$, and for any $A\in K$, let $\mathrm{Id}(A)$
denote the set of identities satisfied by $A$. By a \emph{generalized variety} we mean a class
of algebras $K$ closed under $\mathrm{H}$, $\mathrm{S}$, $\mathrm{P}_f$, and $\mathrm{Pow}$. A collection $\Gamma$ of sets or of classes is
\emph{directed} if for all $A,B\in\Gamma$ there exists $C\in\Gamma$ such that $A\subseteq C$ and $B\subseteq C$. We write
$\mathrm{Var}(K)$, [resp.\ $\mathrm{Gen}(K)$], for the variety, [resp.\ generalized variety], generated by $K$.

An example of a generalized variety that is not a variety is $\mathbf{Nil}$, the class of all
\emph{nilpotent} semigroups, that is, semigroups $S$ with a zero, 0, such that, for some positive
integer $n$, $S^n=0$. $\mathbf{Nil}$ is not a variety as it is not closed under arbitrary products: let
$S_n$ be the relatively free semigroup on a set $X$ in the variety $[x_1x_2\cdots x_n=0]$. Then
$S_1\times S_2\times\cdots\times S_n\times\cdots$ is not nilpotent. (Note that the given equation is equivalent to
\emph{two} identities, namely, $x_1x_2\cdots x_ny=yx_1x_2\cdots x_n=x_1x_2\cdots x_n$, and so does define
a variety.) Although not a variety, $\mathbf{Nil}$ can be characterized within the class of all
semigroups by means of identities: $\mathbf{Nil}$ consists of all semigroups that satisfy \emph{almost
all} (by which we mean all but finitely many) of the identities: $x_1x_2\cdots x_n=0$, ($n=
1,2,\ldots$). The finite members of $\mathbf{Nil}$, which form a pseudovariety of semigroups, are
similarly defined within the class of finite semigroups. This behaviour is representative
of generalized varieties, as we shall see.

All classes of algebras under consideration will be taken to be closed under
isomorphism.

\begin{result}[Theorem]\label{thm:3.1}
The following are equivalent for a class $K$ of algebras.
\begin{enumerate}
\item[(1)] $K$ is a generalized variety;
\item[(2)] $K=\mathrm{HSP}_f\,\mathrm{Pow}(K)$;
\item[(3)] $K$ is the union of some directed family of varieties.
\end{enumerate}
\end{result}

\begin{proof}
(1) $\Rightarrow$ (2) is immediate.

(2) $\Rightarrow$ (3). For each finite collection $K_0\subseteq K$, $\mathrm{P}(K_0)=\mathrm{P}_f\,\mathrm{Pow}(K_0)$ and so
$\mathrm{Var}(K_0)=\mathrm{HSP}(K_0)=\mathrm{HSP}_f\,\mathrm{Pow}(K_0)\subseteq K$. Hence $K$ is a union of the family
$\Gamma=\{\mathrm{Var}(K_0):{}$ $K_0$ is a finite subset of $K\}$. Also, since $\mathrm{Var}(K_1)\cup\mathrm{Var}(K_2)\subseteq\allowbreak
\mathrm{Var}(K_1\cup K_2)$, $\Gamma$ is directed under $\subseteq$, as required.

(3) $\Rightarrow$ (1). Let $K$ be the union of some directed family $\Gamma$ of varieties, and let
$A\in K$, so that $A\in V$ for some $V\in\Gamma$. Then $\mathrm{H}(A)$, $\mathrm{S}(A)$, $\mathrm{Pow}(A)$ are all in $V$,
so that each of these lie in $K$. Let $A_1,A_2,\ldots,A_n\in K$ so that each $A_i$ lies in some
variety $V_i$ of $\Gamma$. Since $\Gamma$ is directed under $\subseteq$, it follows by induction on $n$ that there
exists $V\in\Gamma$ such that $V_1\cup V_2\cup\cdots\cup V_n\subseteq V$, whence $A_1\times A_2\times\cdots\times A_n\in V$
% --- end of offprint page 17 ---
% --- offprint page 18 ---
also, and we infer that $K$ is closed under $\mathrm{P}_f$, as required.
\end{proof}

We next define a \emph{pseudovariety} to be any class of finite algebras closed under $\mathrm{H}$, $\mathrm{S}$,
and $\mathrm{P}_f$. Pseudovarieties are related to generalized varieties by the following theorem.

\begin{result}[Theorem]\label{thm:3.2}
A class $K$ of algebras is a pseudovariety if and only if it consists of
the finite members of some generalized variety.
\end{result}

\begin{proof}
If $K$ is a generalized variety then its finite members certainly form a pseudovariety,
since $\mathrm{H}$, $\mathrm{S}$, and $\mathrm{P}_f$ do not lead out of the class of finite algebras.

Conversely, if $K_0$ is a pseudovariety and $K=\mathrm{Gen}(K_0)$, we claim that every
finite member of $K$ is a member of $K_0$. Take $A$ to be a finite algebra in $K$. Then
there exist $A_1,A_2,\ldots,A_n\in K_0$, and sets $I_1,I_2,\ldots,I_n$, (not necessarily finite), a
subalgebra $B$ of $A_1^{I_1}\times\cdots\times A_n^{I_n}$, and a surjective homomorphism $\phi\colon B\to A$.
For each $a\in A$, we may choose $b_a=(\xi_{1a},\ldots,\xi_{na})\in B$ with $\phi(b_a)=a$. This
choice yields equivalence relations, $\equiv_k$ on each $I_k$, defined by $i\equiv_k j$ if, for all
$a\in A$, $\xi_{ka}(i)=\xi_{ka}(j)$. Note that each $\equiv_k$ has no more than a finite number,
$|A|\cdot|A_k|$, equivalence classes. Letting $J_k=I_k/{\equiv_k}$ we have a homomorphism from
$A_1^{I_1}\times\cdots\times A_n^{I_n}$ to $A_1^{J_1}\times\cdots\times A_n^{J_n}$, $(\zeta_1,\ldots,\zeta_n)\mapsto(\zeta_1',\ldots,\zeta_n')$ where $\zeta_k'([i]_k)=\zeta_k(i)$,
for each $\equiv_k$ class $[i]_k$, and where $i$ is a fixed representative from $[i]_k$, which is
one-to-one on the subalgebra of $B$ generated by the $b_a$. Therefore, since each $J_k$ is finite,
we conclude that $A\in\mathrm{HSP}_f(K_0)$, and so that $A\in K_0$.
\end{proof}

The next theorem, a special case of \cite[Theorem~3]{r5}, is a generalization of the result
of Eilenberg and Schutzenberger~\cite{r17} characterizing pseudovarieties of monoids by
sequences of identities. (Although the latter authors commented that their result held
for universal algebras in general.)

\begin{result}[Theorem]\label{thm:3.3}
Let $K_0$ denote a collection of finite algebras. Then the following are
equivalent.
\begin{enumerate}
\item[(1)] $K_0$ is a pseudovariety.
\item[(2)] There is a chain $V_1\subseteq V_2\subseteq\cdots$ of varieties such that $K_0$ consists of all finite
members of $V_1\cup V_2\cup\cdots$.
\item[(3)] There is a sequence of identities $I\colon\phi_1,\phi_2,\ldots$, such that, for any finite algebra
$A$, $A\in K_0\Leftrightarrow\phi_n\in\mathrm{Id}(A)$ for almost all $n$.
\end{enumerate}
\end{result}

\begin{proof}
(1) implies (3). Suppose that $K$ is a generalized variety with $K_0$ the collection
of finite members of $K$. Let $K_0=\{A_1,A_2,\ldots\}$ and write the set of finite algebras
not in $K$ as $B=\{B_1,B_2,\ldots\}$. For each $j$, $B_j\notin K$, and hence for each $i$, $B_j\notin
\mathrm{Var}\{A_1,A_2,\ldots,A_i\}$, as this variety is contained in $K$ by the proof of Theorem~\ref{thm:3.1}.
Choose an identity $\phi_{ij}\in\mathrm{Id}\{A_1,\ldots,A_i\}-\mathrm{Id}(B_j)$. Let $I\colon\phi_1,\phi_2,\ldots$ be any listing
of those $\phi_{ij}$ with $i>j$. Then, for each $j$, $\phi_n$ is of the form $\phi_{ij}$ for infinitely many $n$,
and each $\phi_{ij}\notin\mathrm{Id}(B_j)$, so that each $B_j$ fails to satisfy infinitely many of the identities
% --- offprint page 19 ---
of $I$. On the other hand, for each $k$, $\phi_n$ is some $\phi_{ij}$ with $i\ge k$ for almost all $n$, and
for all $i\ge k$, $\phi_{ij}\in\mathrm{Id}(A_k)$, so that $A_k$ satisfies almost all of the identities of $I$.

(3) implies (2). If $I\colon\phi_1,\phi_2,\ldots$ is such a sequence of identities, let $V_n$ be the
variety of all algebras defined by the identity sequence $I_n\colon\phi_n,\phi_{n+1},\ldots$. Then
$V_1\subseteq V_2\subseteq\cdots$, and a finite algebra $A$ satisfies almost all the identities of $I$ if and
only if $A$ satisfies all the identities of $I_n$, for some $n\ge1$.

(2) implies (1). This is immediate from Theorem~\ref{thm:3.1}.
\end{proof}

For the remainder of this section all semigroups $S$ under consideration will be
taken as finite.

There is an alternative way of presenting pseudovarieties. Let us return to our
example of the pseudovariety $\mathbf{Nil}$ of all nilpotent semigroups. Let $S$ be a semigroup
and put $k=|S|-|E|+1$, where $E=\E(S)$ is the set of idempotents of $S$. Then
$S^k=SES$, as, for any $k$ elements of $S$, $a_1,a_2,\ldots,a_k$ say, either some product
$A_i=a_1a_2\cdots a_i$ ($i\le k$) is idempotent, or, by the Pigeon Hole Principle, there exists
$i,j$ with $i<j$ such that $A_i=A_j$, whence $A_j=A_i(a_{i+1}\cdots a_j)^t$ $\forall t\ge1$ whereupon,
taking $t$ sufficiently large so as to yield an idempotent power $e$ we obtain $A_j=A_ie$.
In either instance we conclude that $A_k\in SES$. It follows that a finite semigroup $S$
with zero 0 is nilpotent if and only if $\E(S)=\{0\}$, or, equivalently, if and only if the
(unique) idempotent power of every $a\in S$ is 0.

We introduce a unary (single variable) operation, $(\cdot)^\omega$ on the pseudovariety of
all finite semigroups by defining $a^\omega$ as the idempotent of the monogenic semigroup
generated by $a$ in $S$. The pseudovariety $\mathbf{Nil}$ is then determined by the single equation
$x^\omega=0$. This is a clear improvement on the previous situation. Instead of determining
membership of $\mathbf{Nil}$ by verifying that $S$ `ultimately' satisfies some infinite sequence
of identities, the membership criterion has been expressed in a single equation which
goes straight to the heart of the matter. Again we see this when considering the
pseudovariety of all completely regular semigroups (those semigroups which are unions
of groups). This class is defined by the single `pseudoidentity' $x^{\omega+1}=x$, where, of
course, $x^{\omega+1}$ means $x^\omega x$. A corresponding sequence of identities ultimately
determining this class is: $[x=x^{n!+1}, n=1,2,\ldots]$ which is a less transparent definition,
for we have been forced to introduce the factorial function into the equation list, which
has no intrinsic connection with the pseudovariety in question.

As further examples, it is a straightforward exercise to check that the
pseudovarieties $\mathcal{H}$, $\Rc$, and $\mathcal{J}$ of all aperiodic, $\Rc$-trivial, and $\mathcal{J}$-trivial semigroups respectively
are similarly determined by the `pseudoidentities' $[x^\omega=x^{\omega+1}]$, $[(xy)^\omega x=(xy)^\omega]$,
and $[(xy)^\omega x=(xy)^\omega=y(xy)^\omega]=[(xy)^\omega=(yx)^\omega,\ x^\omega=x^{\omega+1}]$ respectively.
Indeed, accepting for the moment that we shall clarify the idea of pseudoidentity and
show that pseudovarieties will be determined by them, a presentation by means of
pseudoidentities can be an efficient way of verifying that a class of algebras does form
a pseudovariety. In addition to the examples just given, consider the pseudovariety
of semigroups determined by $((xy)^\omega(yx)^\omega(xy)^\omega)^\omega=(xy)^\omega$. This pseudoidentity
exactly corresponds to the condition that each regular $\mathcal{D}$-class of $S$ is a (simple)
% --- offprint page 20 ---
semigroup. (To see this, use the fact that any two idempotents, $e$ and $f$, of a finite
semigroup $S$ are $\mathcal{J}$-related, if and only if they are \emph{conjugates}, meaning that there
exist $u,v\in S$ such that $e=uv$ and $f=vu$.) Similarly, the class of all locally
trivial semigroups, that is those semigroups such that $eSe=e$ for all $e\in\E(S)$, is
determined by $x^\omega yx^\omega=x^\omega$. It is not immediate that each of these classes $K$ satisfies
$K=\mathrm{HSP}_f(K)$ otherwise.

The key feature of our `implicit' operation $(\cdot)^\omega$ is that it commutes with
homomorphisms: that is, if $\alpha\colon S\to T$ is a homomorphism between finite semigroups then,
for any $a\in S$, $\alpha(a^\omega)=(\alpha(a))^\omega$. In general, an $n$-ary \emph{implicit operation} $\pi$ on a class
$\mathcal{C}$ of algebras associates to each $A\in\mathcal{C}$ an $n$-ary operation $\pi_A\colon A^n\to A$ in such a
fashion that if $A,B\in\mathcal{C}$ and $\alpha\colon A\to B$ is a homomorphism then:
\[
\pi_B(\alpha(a_1),\ldots,\alpha(a_n))=\alpha(\pi_A(a_1,\ldots,a_n))\quad\forall a_1,\ldots,a_n\in A.
\]
A basic source of implicit operations arises from the term functions within the class
of algebras of a specific type, $\tau$, under consideration---any term, $t(x_1,\ldots,x_n)$ of
type $\tau$ in the variables $x_1,\ldots,x_n$ defines an $n$-ary implicit operation on $\mathcal{C}$ by letting
$t_A$ be the induced $n$-ary operation on $A\in\mathcal{C}$ obtained by substituting $a_i\in A$ for
$x_i$ ($i=1,\ldots,n$). As examples, consider the terms $x^2+y^2$, and $xy^{-1}$. These define
implicit operations on the classes of Rings, and of Inverse Semigroups respectively, as
if $\alpha$ represents a typical homomorphism between members of the classes in question,
$\alpha(a^2+b^2)=(\alpha(a))^2+(\alpha(b))^2$ is always true in the first case, while, $\alpha(ab^{-1})=
\alpha(a)(\alpha(b))^{-1}$ holds in the second. Implicit operations on a class of algebras defined
by term functions are known as \emph{explicit operations}. Every implicit operation $\pi$ on a
pseudovariety is the limit of a sequence of explicit operations $(\pi_n)$ in the sense that
the restrictions of $\pi$ and of $\pi_n$ to all algebras in the pseudovariety of cardinality no
more than $n$ are equal. This is a fundamental result of Reiterman~\cite{r50}, which reveals
the topological nature of the subject. For a brief overview of the topic see Weil~\cite{r58}.

For $A\in\mathcal{C}$ and $n$-ary implicit operations $\pi,\rho$ we write $A\models\pi=\rho$ to mean that
$\pi_A=\rho_A$, and we call $\pi=\rho$ a pseudoidentity for $\mathcal{C}$ that is satisfied by $A$. If $\Sigma$ is a
set of pseudoidentities for $\mathcal{C}$, $A\models\Sigma$ means that $A$ satisfies all the pseudoidentities in
$\Sigma$, and $[\Sigma]_{\mathcal{C}}$ stands for the class of all $A\in\mathcal{C}$ such that $A\models\Sigma$.

\begin{result}[Reiterman's Theorem]\label{thm:3.4}
Let $V$ be a fixed pseudovariety of finite algebras and let
$W\subseteq V$. Then $W$ is a pseudovariety if and only if there is a set $\Sigma$ of pseudoidentities
such that $W=[\Sigma]_V$.
\end{result}

\begin{proof}
The reverse direction presents no difficulties since implicit operations commute
with homomorphisms. To prove the forward implication, let $W$ be a pseudovariety
within $V$ and let $W'=[\Sigma]_V$, where $\Sigma$ is the set of all pseudoidentities each of which
is satisfied by every member of $W$. Clearly $W\subseteq W'$. We prove the reverse inclusion
by showing that if $A\notin W$ then $A\notin W'$.

Since $W$ is a pseudovariety we have, by Theorem~\ref{thm:3.3}, a sequence of identities
$I_0\colon\phi_1,\phi_2,\ldots$ such that $B\in V$ is also in $W$ if and only if $B$ satisfies almost all the $\phi_i$.
% --- end of offprint page 20 ---
% --- offprint page 21 ---
Since $A\notin W$, we can extract a subsequence $I_1$ of $I_0$ such that $A$ satisfies no member
of $I_1$.

Let $k\in N$. As there are, up to isomorphism, only finitely many $B\in W$ with
$|B|\le k$, it follows that all such $B$ satisfy all the identities of $I_1$ after some identity $\phi$
that depends only on $k$. Thus we can draw a subsequence $I_2\colon\phi_{2,1},\phi_{2,2},\ldots$ from $I_1$
with the property that all such $B$ satisfy all the identities of $I_2$, except perhaps those
preceding $\phi_{2,k}$.

Let $n$ denote $|A|$. Form a new sequence of identities $I_3\colon\phi_{3,1},\phi_{3,2},\ldots$ as
follows. Suppose that $\phi_{2,k}$ has the form $f(x_1,x_2,\ldots,x_m)=g(x_1,x_2,\ldots,x_m)$.
Since $A\not\models\phi_{2,k}$, there exist $a_1,a_2,\ldots,a_m\in A$ such that $f(a_1,a_2,\ldots,a_m)\ne
g(a_1,a_2,\ldots,a_m)$. Since there are no more than $n$ distinct members of $A$ in the list, $A$
does not satisfy some consequence of $\phi_{2,k}$ which involves at most $n$ variables. This
yields an identity in $n$ variables, $\phi_{3,k}$, which is not satisfied by $A$, but which is satisfied
by all $B\in W$ with $|B|\le k$, thus forming $I_3\colon\phi_{3,1},\phi_{3,2},\ldots$.

Define the $k$-equivalence of two identities, $f_1=g_1$ and $f_2=g_2$ to occur if the term
functions defined by $f_1$ and $f_2$ coincide on all $B$ with $|B|\le k$, and the term functions
$g_1$ and $g_2$ agree likewise. Since there are, up to isomorphism, only finitely many
$B\in V$ with $|B|\le k$ and, for any such $B$, only finitely many functions $f\colon B^n\to B$,
it follows that for an infinite sequence of identities in no more than $n$ variables, there
is at least one infinite $k$-equivalence class.

Extract our final sequence $I\colon\psi_1,\psi_2,\ldots$ from $I_3$ as follows. Put $\psi_1=\phi_{3,1}$.
Suppose inductively that we have chosen $\psi_1,\ldots,\psi_{k-1}$ and have deleted identities
from $I_3$ in such a way that the remaining sequence is still infinite, begins $\psi_1,\ldots,\psi_{k-1}$,
and all the identities after $\psi_j$ are $j$-equivalent ($j=1,2,\ldots,k-1$). (The inductive
hypothesis clearly holds if $k=2$.) Choose $\psi_k$ from the remaining identities such
that infinitely many of the remaining identities are $k$-equivalent to $\psi_k$, and discard all
those which are not. The identity $\psi_k$ then satisfies the inductive requirements. This
process yields a sequence of identities $I\colon\psi_1,\psi_2,\ldots$ in $n$ variables, none of which
are satisfied by $A$, and such that, for each $B\in V$ with $|B|\le k$, the term functions
defined by the left hand sides of $\psi_k,\psi_{k+1},\ldots$ all coincide on $B$, as do those defined
by the right hand sides. Moreover, if $B\in W$, then $B$ satisfies all of $\psi_k,\psi_{k+1},\ldots$.

We use $I$ to define a pseudoidentity $\pi=\rho$ as follows. Let $B\in V$ be an algebra
with $|B|=k$, and take $\psi_k\colon f_k(x_1,\ldots,x_n)=g_k(x_1,\ldots,x_n)$. Define $\pi_B\colon B^n\to B$
by $\pi_B(b_1,\ldots,b_n)=f_k(b_1,\ldots,b_n)$, and similarly define $\rho$ using $g_k$. To show
that $\pi$ is an $n$-ary implicit operation, let $\alpha\colon B\to C$ be a homomorphism. Then
$|\alpha(B)|=l\le k$. We obtain:
\begin{align*}
\alpha(\pi_B(b_1,\ldots,b_n)) &= \alpha(f_k(b_1,\ldots,b_n))\\
&= f_k(\alpha(b_1),\ldots,\alpha(b_n))=f_l(\alpha(b_1),\ldots,\alpha(b_n))
\end{align*}
as $f_k$ and $f_l$ are $l$-equivalent, which then equals $\pi_C(\alpha(b_1),\ldots,\alpha(b_n))$. Similarly $\rho$
is an $n$-ary implicit operation, and so $\pi=\rho$ is a pseudoidentity on $V$.

Now for any $B\in W$ with $|B|=k$ say, $\pi_B=f_k=g_k=\rho_B$, and thus $(\pi=\rho)\in
\Sigma$. Nevertheless, $A\not\models\pi=\rho$. To see this recall that $A$ does not satisfy $\psi_n\colon f_n=g_n$,
% --- offprint page 22 ---
and so there exist $a_1,\ldots,a_n\in A$ such that:
\[
\pi_A(a_1,\ldots,a_n)=f_n(a_1,\ldots,a_n)\ne g_n(a_1,\ldots,a_n)=\rho_A(a_1,\ldots,a_n).
\]
Thus $A\notin W'$, which completes the proof of Reiterman's Theorem.
\end{proof}

The preceding proof, taken from~\cite{r29}, is free from topology, and has the advantage
of not invoking the Axiom of Choice. (In the original proof, the axiom is implicitly
employed when the Tychonoff Theorem is invoked to ensure compactness of a certain
direct product of compact spaces.) We can also replace the phrase `set of
pseudoidentities' $\Sigma$, by a `sequence of pseudoidentities': the proof constructs for each finite
algebra $A$ not in the given pseudovariety a pseudoidentity admitted by the pseudovariety
$W$ which serves to disqualify $A$. The sequence so formed will then be a defining
set of pseudoidentities for $W$.

Pseudoidentities can be used to capture varietal properties and so assist in the
search for the calculation of joins in the lattice of pseudovarieties in a technique
analogous to that used in lattices of varieties in general. For example, it is
straightforward to verify that all $\Rc$-trivial and all $\mathcal{L}$-trivial semigroups satisfy the pseudoidentity:
$(xy)^\omega x(zx)^\omega=(xy)^\omega(zx)^\omega$, and so the pseudovariety $\V$ defined by this single
pseudoidentity is an upper bound for the join, $\Rc\vee\mathcal{L}$, in the lattice of all pseudovarieties
of finite semigroups. We then can consider $\V$ as a possible candidate for $\Rc\vee\mathcal{L}$, and
indeed in~\cite{r4} Almeida and Azevedo proved that $\V=\Rc\vee\mathcal{L}$, and thus showed that the
membership problem for $\Rc\vee\mathcal{L}$ is decidable. The proof makes use of Reiterman's
Theorem and a precise description of all the pseudoidentities of $\V$. An interesting open
question is whether or not the pseudovariety of all finite semigroups is join irreducible.
One would expect it to be, but, surprisingly perhaps, it was proved by Almeida in~\cite{r3},
that there exist two pseudovarieties $\mathcal{J}_1,\mathcal{J}_2$, lying below $\mathcal{J}$, the pseudovariety of all
$\mathcal{J}$-trivial semigroups, such that $\mathcal{J}=\mathcal{J}_1\vee\mathcal{J}_2$. The proof again uses the approach
outlined above to show that $\Rc\vee\mathcal{L}=\V$, along with the completeness theorem from
equational logic.

\section{Epimorphisms, dominions, and the Zigzag Theorem}

The semigroup $U=(Z,\cdot)$, the integers under multiplication, is a `large'
subsemigroup of $S=(Q,\cdot)$, the rationals under multiplication in that $U$ generates $S$ as
a group. A consequence of this is that $U$ \emph{dominates} $S$ in the sense that, for any
two semigroup homomorphisms $\alpha,\beta\colon S\to T$, if $\alpha|U=\beta|U$ then $\alpha=\beta$. To
verify this, we need only check that, in these circumstances, $\alpha(u^{-1})=\beta(u^{-1})$
$\forall u\in U$. Indeed, let us be more general and take $U$ to be a \emph{full} subsemigroup
of an inverse semigroup $S$, meaning that $\E(U)=\E(S)$, and suppose that $U$
generates $S$ as an inverse semigroup. The following meandering calculation proves
the point: $\alpha(u^{-1})=\alpha(u^{-1}uu^{-1})=\alpha(u^{-1}u)\alpha(u^{-1})=\beta(u^{-1}u)\alpha(u^{-1})$ (since
% --- offprint page 23 ---
$u^{-1}u\in U$) $=\beta(u^{-1})\beta(u)\alpha(u^{-1})=\beta(u^{-1})\alpha(u)\alpha(u^{-1})=\beta(u^{-1})\alpha(uu^{-1})=
\beta(u^{-1})\beta(uu^{-1})=\beta(u^{-1}uu^{-1})=\beta(u^{-1})$. This gives:

\begin{result}[Proposition]\label{prop:4.1}
If $U$ is a full subsemigroup of an inverse semigroup $S$ which
generates $S$ as an inverse semigroup, then $U$ dominates $S$.
\end{result}

We can now give an example of a finite semigroup $S$ with a dominating
subsemigroup $U$. Let $S$ be the 5-element combinatorial Brandt semigroup $M^0[1;I,I;\Delta]$,
where $|I|=2$, $1$ denotes the trivial group, and $\Delta$ denotes the $2\times2$ identity matrix.
By the first proposition, $S$ is dominated by its subsemigroup $U=\{(1;1,1),(1;1,2),
(1;2,2),0\}$. Our two examples so far show that it is possible for commutative
semigroups, and for finite semigroups, to possess proper dominating subsemigroups. Our
goal in this section will be to show, through an application of Ramsey's Theorem,
that this is not possible for the finite commutative semigroups. For a more extensive
introduction to this topic, see Chapter~4 of~\cite{r30}.

First we look at the connection between epimorphisms and dominions. We shall
henceforth write our mappings from left to right.

We begin by noting that if a product of two homomorphisms $\alpha\beta$ is an epimorphism
(that is, is pre-cancellative, or left cancellative) then $\beta$ is an epimorphism, and that the
composition of two epimorphisms is itself an epimorphism. From this it follows that
a homomorphism $\alpha\colon S\to T$ is epi if and only if the same is true of the corresponding
inclusion $i\colon S\alpha\to T$. If this is the case we say that $S\alpha$ is \emph{dense} or is \emph{epimorphically
embedded} in $T$. Therefore the study of epimorphisms is equivalent to the study of
epimorphic embeddings.

We have seen a class of examples above in which a semigroup $S$ is dominated
by a subsemigroup $U$. For an arbitrary subsemigroup $U$ of a semigroup $S$ however,
the domination of $U$ may only be partial. In general, we define the \emph{dominion} of
$U$ in $S$, denoted by $\mathrm{Dom}(U,S)$, to consist of all elements $d\in S$ which are
\emph{dominated} by $U$ in the sense that whenever $\alpha,\beta\colon S\to T$ are homomorphisms such that
$\alpha|U=\beta|U$ then $d\alpha=d\beta$. It is easy to see that $\mathrm{Dom}(U,S)$ is a subsemigroup of
$S$ containing $U$; indeed, it is routine to verify that $\mathrm{Dom}(\cdot,S)$ defines a closure
operator on the subsemigroups of $S$ in that $U\subseteq\mathrm{Dom}(U,S)$, and if $U\subseteq V\subseteq S$
then $\mathrm{Dom}(U,S)\subseteq\mathrm{Dom}(V,S)$, and $\mathrm{Dom}(\mathrm{Dom}(U,S),S)=\mathrm{Dom}(U,S)$. We call
a semigroup $U$ \emph{closed} in $S$ if $\mathrm{Dom}(U,S)=U$, and $U$ is \emph{absolutely closed} if it is
closed in every containing semigroup $S$. At the other extreme, $U$ is dense in $S$ if
$\mathrm{Dom}(U,S)=S$. A weaker condition on $U$ than that of being absolutely closed is that
of being \emph{saturated}, which means that $U$ cannot be properly epimorphically embedded
in another semigroup. All these definitions can of course be applied equally well to
other algebras, although for some they do not lead to an interesting theory, for instance,
all objects are absolutely closed in the category of groups and group morphisms. This
is because to say that an algebra $A$ is absolutely closed is equivalent to saying that $A$ is
a so-called special amalgamation base. Every group is an amalgamation base of any
group amalgam in which it is embedded, as every group amalgam can be embedded
in a group without collapse (Schreier's Theorem). However, finding an elementary
% --- end of offprint page 23 ---
% --- offprint page 24 ---
proof that every epimorphism from one group to another is necessarily surjective is
an interesting exercise (see~\cite{r42}).

There are several points to note. First, it follows from these definitions that to
say that every epi from a semigroup $U$ is onto is equivalent to saying that every
homomorphic image of $U$ is saturated. (There does exist a saturated semigroup with
a morphic image which is not; \cite[Example~2]{r27}). Also, there is no reason to expect
that a subsemigroup is dense in its own dominion: for a counterexample see Ex.~4.1.5
of~\cite{r30}. Finally, the notion of dominion could be introduced more generally for
subsets $U$ of $S$, but in that case we see that $\mathrm{Dom}(U,S)=\mathrm{Dom}(\bar U,S)$, where $\bar U$ is the
subsemigroup of $S$ generated by $U$. Semigroup dominions are described completely
by the following theorem.

\begin{result}[Isbell's Zigzag Theorem]\label{thm:4.2}
Let $U$ be a subsemigroup of $S$. Then $d\in\mathrm{Dom}(U,S)$
if and only if $d\in U$ or there is a series of factorizations of $d$ as follows:
\[
d=u_0y_1=x_1u_1y_1=x_1u_2y_2=x_2u_3y_2=\cdots=x_mu_{2m-1}y_m=x_mu_{2m},
\]
where $u_i\in U$, $x_i,y_i\in S$, $u_0=x_1u_1$, $u_{2i-1}y_i=u_{2i}y_{i+1}$, $x_iu_{2i}=x_{i+1}u_{2i+1}$
$(1\le i\le m-1)$ and $u_{2m-1}y_m=u_{2m}$.
\end{result}

Such equations are called a \emph{zigzag in $S$ over $U$} with \emph{value} $d$, \emph{length} $m$, and \emph{spine}
$u_0,u_1,\ldots,u_{2m}$ (in that order). To familiarize himself with the zigzag equations,
the reader may wish to pause to write down appropriate (length one) zigzags for the
element $u^{-1}$ of our first example, and the element $(1;2,1)$ of our second.

The proof below is not the original, due to Isbell~\cite{r38}, nor that based on tensor
products to be found in Howie~\cite{r35}. It is a combinatorial proof that uses a construction
which owes its origins to the theory of HNN extensions in group theory. The proof is
however self-contained and short, originally appearing in~\cite{r31}.

\begin{proof}
The reverse implication follows from a straightforward manipulation of the
zigzag which is a direct generalization of the calculation of our first example. Suppose
that $d$ is the value of a length $m$ zigzag $Z$, as given in the statement of the theorem. Let
$\alpha,\beta$ be two homomorphisms from $S$ to a semigroup $T$ which agree on $U$, and extend
$\alpha$ and $\beta$ to homomorphisms from $S^1$ to $T^1$ by defining $1\alpha=1=1\beta$ if $1\notin S$. Taking
$x_0=y_{m+1}=1$, we show inductively that $d\alpha=(x_iu_{2i})\beta y_{i+1}\alpha$ for $i=0,1,\ldots,m$.
In particular, this gives the required $d\alpha=(x_mu_{2m})\beta=d\beta$. Now,
\[
d\alpha=(u_0y_1)\alpha=u_0\alpha y_1\alpha=u_0\beta y_1\alpha=(x_0u_0)\beta y_1\alpha.
\]
Suppose inductively that $d\alpha=(x_iu_{2i})\beta y_{i+1}\alpha$ $(0\le i\le m-1)$. Then using the
zigzag equations we obtain:
\begin{align*}
d\alpha &= (x_{i+1}u_{2i+1})\beta y_{i+1}\alpha=x_{i+1}\beta u_{2i+1}\beta y_{i+1}\alpha\\
&= x_{i+1}\beta u_{2i+1}\alpha y_{i+1}\alpha=x_{i+1}\beta(u_{2i+1}y_{i+1})\alpha\\
&= x_{i+1}\beta(u_{2i+2}y_{i+2})\alpha=x_{i+1}\beta u_{2i+2}\alpha y_{i+2}\alpha\\
&= x_{i+1}\beta u_{2i+2}\beta y_{i+2}\alpha=(x_{i+1}u_{2i+2})\beta y_{i+2}\alpha,
\end{align*}
% --- offprint page 25 ---
thus completing the proof in this direction.

Conversely, suppose that $d\in\mathrm{Dom}(U,S)\setminus U$. Form a semigroup $H$ by adjoining
a new element $t$ to $S$ subject to the relations $t^2=1$, $tu=ut$, and $tut=u$ for
all $u\in U$ (the latter relation is a consequence of the others, but it is convenient in
the word argument to follow to regard it as an elementary relation). Consider the
homomorphisms $\phi_1,\phi_2\colon S\to H$ whereby $s\phi_1=s$, and $s\phi_2=tst$. (In fact both
these mappings are embeddings, but we do not use this here.) Clearly $\phi_1|U=\phi_2|U$
so that $tdt=d$, or what is the same, $td=dt$ in $H$. We prove that the latter equation
implies that $d$ is the value of some zigzag in $S$ over $U$.

Since $td=dt$, there is a sequence of transitions of minimal length $I\colon td\to
\cdots\to dt$, where each transition $pwq\to pw'q$ $(p,w,w',q\in H)$ is either a
\emph{$t$-transition}, that is involves a relation in which $t$ occurs, or is a \emph{refactorization}, that is
$w=w'$ in $S$. We claim that no transition in $I$ involves any of the relations $t^2=1$ or
$tut=u$ $(u\in U)$. Suppose to the contrary that $I$ contains a transition $\alpha\colon pq\to pt^2q$
$(p,q\in H)$. Clearly $\alpha$ is not the final transition of $I$, so consider the subsequent
transition $\beta\colon pt^2q\to$. The right hand side of $\beta$ has one of the forms (i) $pq$; (ii) $p't^2q$;
(iii) $pt^2q'$; (iv) the product $p$ has the form $p'u$ or $p'tu$ $(u\in U)$; or (v) a similar
remark applies to $q$. In case (iv) $\beta$ could then have the form $\beta\colon p'ut^2q\to p'tutq$ or
$\beta\colon p'tut^2q\to p'utq$, as the case may be. Dual remarks apply to case (v). Therefore
cases (i), (iv), and (v) contradict our minimum length assumption on $I$. In cases (ii)
and (iii) however, the two transitions $\alpha$ and $\beta$ can be performed in the opposite order
without changing the net effect. It follows that all transitions of the form $pq\to pt^2q$
can be taken to appear together at the end of $I$, and thus there are none.

Next suppose that $\alpha$ has the form $puq\to ptutq$, and once again consider the
next transition $\beta$. If $p$ has the form $p'v$, $p't$, or $p'tv$ $(v\in U)$ then $\beta$ could have the
form $p'vtutq\to p'tvutq$, $p'ttutq\to p'utq$, or $p'tvtutq\to p'vutq$ respectively.
In each case the pair $\alpha,\beta$ could be replaced by single transitions: $p'vuq\to p'tvutq$,
$p'tuq\to p'utq$, or $p'tvuq\to p'vutq$ respectively. Again, dual remarks apply if
$q$ has one of the corresponding forms $vq'$, $tq'$, or $vtq'$. Another possibility for $\beta$ is
$ptutq\to put^2q$, or $ptutq\to pt^2q$, but here again, $\alpha$ and $\beta$ could be replaced by
a single transition. Again, for $\beta$ to cancel $\alpha$ would contradict the minimality of the
length of $I$, leaving as the remaining possibilities that $\beta$ involves only $p$, or only $q$,
or has the form $ptutq\to pt^2ut^2q$. Arguing similarly to above, we conclude that all
the transitions of the form $puq\to ptutq$ can be taken to occur together at the end of
$I$, and so there are none.

Call a $t$-transition of the form $putq\to ptuq$ [resp.\ $ptuq\to putq$] a \emph{left} [resp.\
\emph{right}] \emph{transition}, so that our sequence $I$ consists entirely of refactorizations and of
left and right transitions, with exactly one occurrence of the letter $t$ in each word of $I$.
Suppose that $ptq$ is a product occurring in $I$, and that the next $t$-transition occurring in
the sequence is a left transition. We may assume that this transition occurs immediately,
or is preceded by just one refactorization of the form $ptq\to p'utq$, for it is clear
that any refactorization of $p$ can be performed in one step, while any refactorization
of $q$ can be postponed until after the left transition. Next, suppose that $I$ contains two
% --- offprint page 26 ---
left transitions with no intervening right transition, which we may assume to have the
form:
\[
putq\to ptuq\to p'vtuq\to p'tvuq,
\]
or simply
\[
p'vutq\to p'vtuq\to p'tvuq\quad(u,v\in U).
\]
In the latter case the pair of transitions can be replaced by a single left transition, while
the three transitions of the first case may be replaced by two:
\[
putq\to p'vutq\to p'tvuq.
\]

Coupling all this with the dual arguments for right transitions allows us to conclude
that $I$ consists of alternate left and right transitions, separated by a single
refactorization; furthermore, both the first and last $t$-transitions are right. The sequence $I$ then
yields equalities in $H$ of the form:
\begin{align*}
td &= tu_0y_1=u_0ty_1=x_1u_1ty_1=x_1tu_1y_1=x_1tu_2y_2=x_1u_2ty_2\\
&= x_2u_3ty_2=\cdots=x_{m-1}u_{2m-2}ty_m=x_mu_{2m-1}ty_m\\
&= x_mtu_{2m-1}y_m=x_mtu_{2m}=x_mu_{2m}t=dt,
\end{align*}
for some $m\ge1$, $u_i\in U$ $(0\le i\le2m)$, $x_i,y_i\in S^1$, and $u_0=x_1u_1$, $u_{2i-1}y_i=
u_{2i}y_{i+1}$, $x_iu_{2i}=x_{i+1}u_{2i+1}$ $(1\le i\le m-1)$, and $u_{2m-1}y_m=u_{2m}$. In fact,
$x_i,y_i\in S$, for if $x_i=1$, then in $S$ we have:
\[
d=u_0y_1=x_1u_1y_1=x_1u_2y_2=\cdots=u_{2i}y_{i+1}=\cdots=x_mu_{2m};
\]
and so that $I$ could be shortened by beginning with $td\to tu_{2i}y_{i+1}$, with a dual
remark applying if some $y_i=1$. In other words, $d$ is the value of the zigzag defined
by deleting all instances of the letter $t$ in the above equations, thus completing the
proof.
\end{proof}

Since epimorphisms are a generalization of surjective homomorphisms, they might
be expected to share some structure preserving qualities, and indeed the epimorphic
image of a commutative semigroup is commutative, a result that we shall need in
our main application of the Zigzag Theorem. We show a stronger result, the proof of
which is curiously reminiscent of the technique of proof that we have just employed.
What is more, the proof clearly demonstrates the efficacy of the Zigzag Theorem---I
know of no way of proving this result without recourse to its use.

\begin{result}[Theorem \textmd{(\cite{r37})}]\label{thm:4.3}
Let $U$ be a commutative subsemigroup of a semigroup $S$. Then
$\mathrm{Dom}(U,S)$ is commutative.
\end{result}

\begin{proof}
Let $Z$ be a zigzag for some $d\in\mathrm{Dom}(U,S)$ and let $u\in U$. Then
\begin{align*}
ud &= uu_0y_1=u_0uy_1=x_1u_1uy_1=x_1uu_1y_1=x_1uu_2y_2=\cdots\\
&= x_mu_{2m-1}uy_m=x_muu_{2m-1}y_m=x_muu_{2m}=x_mu_{2m}u=du,
\end{align*}
% --- end of offprint page 26 ---
% --- offprint page 27 ---
from which it follows that $U$ is central in its dominion. It remains to show that any
two members $d,t\in\mathrm{Dom}(U,S)$ also commute. Since $t$ commutes with all members
of the spine of $Z$, (by the previous argument), we may repeat the argument with $u$
replaced by $t$ to conclude that $td=dt$.
\end{proof}

\begin{result}[Theorem]\label{thm:4.4}
Any epimorphism $\alpha\colon S\to T$ from a finite commutative semigroup $S$
to another semigroup $T$ is surjective.
\end{result}

\begin{proof}
Suppose that $\alpha$ is an epimorphism. The inclusion $i\colon S\alpha\to T$ is then an
epimorphism from the commutative semigroup $S\alpha$ into $T$, which is itself commutative
by Theorem~\ref{thm:4.3}. It follows that it is enough for us to prove that any epimorphic
embedding of a finite commutative semigroup $U$ into a (commutative) semigroup $S$
is necessarily onto.

First we show that there exists $d\in S\setminus U$ which has a zigzag of minimum length in
$S$ over $U$, the first spine member of which is an idempotent. Take any $d_0\in S\setminus U$ and,
using the Zigzag Theorem, factorize $d_0=a_1d_1=a_1a_2d_2=\cdots=a_1a_2\cdots a_id_i=
\cdots$, where $d_j=a_{j+1}d_{j+1}$ is the first line of a zigzag with value $d_j$ of minimum
length amongst all zigzags in $S$ over $U$ with value $d_j$ $(j=0,1,2,\ldots)$. Consider
the sequence $(a_1,a_2,\ldots)$ in $U$ and invoke Ramsey's Theorem through Lemma~\ref{lem:1.2}
to infer that $e=a_ma_{m+1}\cdots a_n\in\E(U)$ for some indices $m$ and $n$. Put $d=d_{m-1}$;
then, of all zigzags in $S$ over $U$ with value $d$ there is one of minimum length which
begins $d=a_md_m=x_1bd_m=x_1cy_2$ say, where $a_m=x_1b$, $bd_m=cy_2$. We replace
the first two lines of this zigzag by $d=ed_n=x_1ba_{m+1}a_{m+2}\cdots a_nd_n=x_1cy_2$ with
$e=a_ma_{m+1}\cdots a_n=x_1ba_{m+1}a_{m+2}\cdots a_n$ and $ba_{m+1}a_{m+2}\cdots a_nd_n=bd_m=cy_2$ to
yield a zigzag of the same minimum length for $d$ the first spine member of which is
an idempotent.

We now derive a contradiction by showing that any zigzag in $S$ over $U$ of length
$m>1$, the first spine member of which is an idempotent, can be replaced by a zigzag
of length $m-1$ with the same value. (A slight modification of the argument shows
that in the $m=1$ case the value of the zigzag is a member of $U$.)

Take $d\in S\setminus U$ with $d=a_0y_1=x_1a_1y_1=\cdots=x_ma_{2m-1}y_m=x_ma_{2m}$, a zigzag
in $S$ over $U$ with value $d$ such that $a_0\in\E(U)$. Since $U$ is finite it satisfies some
identity $x^k=x^l$ for some $k<l$. A required zigzag is as follows:
\begin{align*}
d &= a_0a_1^{l-k-1}a_2y_2\\
&= x_2a_3a_1^{l-k}y_2\\
&= x_2a_1^{l-k}a_4y_3\\
&= x_3a_5a_1^{l-k}y_3\\
&\ \ \vdots\\
&= x_ia_{2i-1}a_1^{l-k}y_i\\
&= x_ia_1^{l-k}a_{2i}y_{i+1}\\
% --- offprint page 28 ---
&= x_{i+1}a_{2i+1}a_1^{l-k}y_{i+1}\\
&\ \ \vdots\\
&= x_{m-1}a_1^{l-k}a_{2m-2}y_m\\
&= x_ma_{2m-1}a_1^{l-k}y_m\\
&= x_ma_1^{l-k}a_{2m}
\end{align*}
with
\begin{alignat*}{2}
a_0a_1^{l-k-1}a_2&=x_2a_3a_1^{l-k},\quad x_ia_1^{l-k}a_{2i}=x_{i+1}a_{2i+1}a_1^{l-k}, &\qquad& i=2,3,\ldots,m-1,\\
a_{2i-1}a_1^{l-k}y_i&=a_1^{l-k}a_{2i}y_{i+1}, && i=2,3,\ldots,m-1,\\
\text{and}\quad a_{2m-1}a_1^{l-k}y_m&=a_1^{l-k}a_{2m}.
\end{alignat*}

We next verify the required zigzag equalities. First, the value of the new zigzag is
$d$ as:
\begin{align*}
a_0a_1^{l-k-1}a_2y_2 &= a_0^ka_1^{l-k-1}a_2y_2=(x_1a_1)^ka_1^{l-k-1}a_2y_2=x_1^ka_1^{l-1}a_2y_2\\
&= x_1^ka_1^ly_1=x_1^ka_1^ky_1=(x_1a_1)^ky_1=a_0^ky_1=a_0y_1=d.
\end{align*}
Next, $a_0a_1^{l-k-1}a_2=x_1a_1^{l-k}a_2=x_1a_2a_1^{l-k}=x_2a_3a_1^{l-k}$, and in general,
\begin{alignat*}{2}
x_ia_1^{l-k}a_{2i}&=x_ia_{2i}a_1^{l-k}=x_{i+1}a_{2i+1}a_1^{l-k}, &\qquad& i=2,3,\ldots,m-1\\
a_{2i-1}a_1^{l-k}y_i&=a_1^{l-k}a_{2i-1}y_i=a_1^{l-k}a_{2i}y_{i+1}, && i=1,2,\ldots,m,
\end{alignat*}
where we take $y_{m+1}=1$, as required.
\end{proof}

The argument of this proof is amplified in~\cite{r25} where it is shown that any
epimorphism from a finite semigroup $S$ is surjective if $SES$, the ideal generated by the
idempotents of $S$, satisfies some non-trivial permutation identity. In this case it
follows from a theorem of Khan~\cite{r40} that $SES$ in fact satisfies the \emph{normality identity}
$xyzw=xzyw$, and so the condition is effective, and indeed often gives the best
practical way of showing that certain small semigroups are saturated. That all finite
commutative semigroups are saturated was first shown in~\cite{r37}, where it was proved
that a sufficient condition for saturation of a commutative semigroup is the
descending chain condition on principal ideals. Other classes of saturated semigroups are
the classes of nilpotent semigroups, generalized inverse semigroups (orthodox
semigroups the idempotents of which form a normal band), and the class of completely
semisimple semigroups with no infinite chain of $\mathcal{J}$-classes (which includes all finite
regular semigroups, and all completely 0-simple semigroups). Recently I have proved
that any epimorphism from a locally inverse semigroup is surjective,~\cite{r33}. (A regular
semigroup $S$ is \emph{locally inverse} if each local subsemigroup $eSe$ is inverse for each
$e\in\E(S)$. This extends the above quoted result on generalized inverse semigroups
which are exactly the orthodox locally inverse semigroups~\cite{r60}.) On the other hand,
non-saturated classes include bands, commutative cancellative semigroups (as seen in
% --- offprint page 29 ---
our first example), commutative periodic semigroups, and finite idempotent-generated
semigroups.

The following classes of semigroups are absolutely closed: right simple
semigroups, full (and partial) transformation semigroups, inverse semigroups, (which,
more generally, have the strong amalgamation property), finite monogenic semigroups,
and the semigroup of all endomorphisms of a vector space over a division ring.
Semigroups which lack this property include finite null semigroups, finite right normal
bands, and finite rectangular bands.

These results, most of which can be found in~\cite{r30}, all depend for their proof on the
Zigzag Theorem. A similar theorem arises in Ring Theory and is used to establish a
similar theory, (see, for example,~\cite{r28}).

Although much is known, the following questions, I believe, remain open:
\begin{enumerate}
\item[(1)] Is the class of absolutely closed semigroups closed under the taking of (a)
homomorphic images; or (b) ideals?
\item[(2)] Is the class of saturated semigroups closed under the taking of (a) direct products;
(b) ideals; and (c) adjunction of an identity?
\end{enumerate}
The class of absolutely closed semigroups is not closed under the adjunction of an
identity: the Baer--Levi semigroup $U$ on the base set $N$ (the semigroup of all injective
mappings whose ranges have infinite complements) is absolutely closed because it is
right simple, however $\mathrm{Dom}(U^1,\mathcal{T}_N)=V$, where $V$ is the submonoid of all injective
mappings of the full transformation semigroup $\mathcal{T}_N$ \cite[Example~7]{r27}.

Zigzags fully describe dominions in the categories of Semigroups, and Commutative
Semigroups~\cite{r37}, and the proof of the Zigzag Theorem in~\cite{r35} (making use
of tensor products) adapts to show that the same is true in the category of finite
semigroups. Since every (finite) semigroup can be embedded in a (finite) regular
semigroup, it follows that the Zigzag Theorem also holds in the categories of Finite
Semigroups and Finite Regular Semigroups. A long-standing open question is:
\begin{enumerate}
\item[(3)] Does the Zigzag Theorem hold in the category of Bands?
\end{enumerate}
A category of semigroups in which zigzags do not fully describe dominions is the
variety $[x^2y^2=y^2x^2]$. This example, due to T.\,E.~Hall~\cite{r23}, is also Ex.~4.2.3 of~\cite{r30}.

\section{Biordered sets}

The \emph{biordered set} of a semigroup $S$ consists of its set of idempotents $E=\E(S)$,
together with a partial multiplication inherited from $S$ with domain $D_E=\{(e,f)\in
E\times E: ef \text{ or } fe\in\{e,f\}\}$. (Note that if $ef\in\{e,f\}$, let us say $ef=f$, then
$fe\in E$.) This type of algebra, which has been axiomatized by Nambooripad~\cite{r44}, can
be regarded as the `skeleton' of the semigroup, which influences its overall shape. The
% --- end of offprint page 29 ---
% --- offprint page 30 ---
degree of this influence is variable: for groups, and for idempotent-free semigroups,
the notion is irrelevant, but, for semibands (idempotent-generated semigroups) the
opposite is true, and, in particular, any fundamental regular semiband is determined
by its biordered set (\emph{fundamental} meaning that the largest congruence contained in
Green's $\mathcal{H}$ relation is trivial).

A basic question addressed in the Ph.D.\ thesis of David Easdown was whether or
not a given biordered set could arise from a semigroup of a particular class, or whether
it is somehow forbidden. This was motivated by a theorem of Nambooripad which says
that a biordered set can arise from a regular semigroup if and only if every so-called
`sandwich set', $\mathrm{S}(e,f)$, of a pair of idempotents is not empty. Easdown introduced a
fundamental representation theorem for biordered sets which allowed him to recover
Nambooripad's result and to give similar characterizations for the classes of bands,
unions of groups, E-solid semigroups, finite semigroups, periodic semigroups, group
bound semigroups, and eventually regular semigroups.

The situation in which one is `given a biordered set' needs to be clarified. We
might begin with a semigroup and consider its biordered set, but this severely limits
our approach. In practice, one might begin with some `arrangement' of idempotents
and wish to decide, say, whether such an arrangement might represent the biordered set
of a finite semigroup. Before proceeding, we would want to know whether the given
arrangement could represent the biordered set of any semigroup at all, and to answer
such a question requires a system of axioms which formally captures the essential
properties of a biordered set, and two such (equivalent) systems were invented by
Nambooripad~\cite{r44}. These axioms take some time to become familiar! Their statement
is complicated, (but the Easdown arrow notation can facilitate their use (see~\cite{r30})). For
instance, Axiom B4 states that if $e,f,g\in E$ are such that $f=ef$, $g=eg$ and
$(fe)(ge)=fe$, then there exists $f'\in E$ such that $ef'=f'=f'g$ and $f'e=fe$.
In a semigroup, this is satisfied by taking $f'=fg$ for then $ef'=f'=f'g$ and
\[
f'^2=fgfg=f(eg)(ef)g=(fe)(ge)fg=(fe)(fg)=f(efg)=f^2g=f'
\]
and
\[
f'e=fge=f(eg)e=(fe)(ge)=fe.
\]
That these axioms are appropriate was proved by Easdown~\cite{r15} by showing that any
abstract biordered set is the biordered set of some semigroup. The proof strategy is
to begin with the free semigroup $F_E$, where $E$ is a given biordered set with domain
$D_E$, and show that $E$ is the biordered set of $F/\rho$, where $\rho$ is the congruence on $F$
generated by $\rho_0=\{(z,xy):(x,y)\in D_E \text{ and } xy=z\}$. The proof then involves the
demonstration of three conditions:
\begin{enumerate}
\item[(i)] $e,f\in E$ and $e\rho f\Rightarrow e=f$ (no collapse);
\item[(ii)] $ef=e\Leftrightarrow ef\rho e$ and $fe=e\Leftrightarrow fe\rho e$ (no new biordered set relations);
\item[(iii)] $w\in F$ and $w^2\rho w\Leftrightarrow w\rho e$ for some $e\in E$ (no new idempotents).
\end{enumerate}
The proof of (iii) involved a particularly difficult word argument. If we satisfy
ourselves with verifying just conditions (i) and (ii), we can still infer the weaker result
% --- offprint page 31 ---
that $E$ is a biordered subset of $F/\rho$, an idea which we now explain. In general, for a
biordered set $E$ we call $F\subset E$ a \emph{biordered subset} of $E$ if $F$ is a \emph{full partial subalgebra}
of $E$, in the sense that $D_F=D_E\cap(F\times F)$ and that $F$ satisfies all the biordered
set axioms (which we have not stated here, but are not all automatically inherited
by $F$: Axiom B4, and its dual, B4$^*$, are implications which require, in specified
circumstances, the existence of an element of $F$ with certain properties). If $E$ and $F$
are biordered sets and $\theta\colon E\to F$ is a mapping, then $\theta$ is a \emph{biordered set morphism}
if $\theta$ satisfies:
\[
(e,f)\in D_E\Rightarrow(e\theta,f\theta)\in D_F\quad\text{and}\quad(ef)\theta=e\theta f\theta.
\]
We call $\theta$ a \emph{biordered set isomorphism} if it is an isomorphism of partial algebras; that
is a bijection such that both $\theta$ and $\theta^{-1}$ are morphisms. The requirement that $\theta^{-1}$
also be a morphism is not automatically satisfied by partial algebras: without it, the
possibility arises that $F$ might have products for which there are no counterparts in $E$.

Returning to our conditions (i) and (ii) above, given that they hold, it follows that
the mapping whereby $e\mapsto e\rho$ is an injective biordered set morphism, and indeed it
defines a biordered set isomorphism onto a biordered subset of the biordered set of
$F/\rho$. Thus the satisfaction of (i) and (ii) proves that every biordered set is a biordered
subset of some semigroup. This fact was first established by Easdown~\cite{r14} using a
different construction which has proved to be very fruitful, and is akin to the classical idea
of the Schutzenberger representation of a semigroup by action on $\Rc$- and $\mathcal{L}$-classes.

For a biordered set $E$ define the equivalence $\mathcal{L}'$ by the rule that $e\mathcal{L}'f$ if and only
if $e=ef$ and $f=fe$. Dually, we define the $\Rc'$-classes of $E$. Denote the set of $\mathcal{L}'$-
and of $\Rc'$-classes of $E$ by $E/\mathcal{L}'$ and of $E/\Rc'$ respectively. An arbitrary member of
$E/\mathcal{L}'$ [resp.\ $E/\Rc'$] will be denoted by $L$ [resp.\ $R$] and the $\mathcal{L}'$-class [resp.\ $\Rc'$-class]
containing a particular $e\in E$ will be written as $L_e$ [resp.\ $R_e$]; the notation is chosen in
recognition of the fact that biordered sets model biordered sets of semigroups, in which
case the $\mathcal{L}'$ and $\Rc'$ relations are just the corresponding Green's relations restricted to
the idempotents.

For convenience, we shall write the full transformation semigroup on a set $X$ by
$T(X)$, while its left-right dual will be written as $T^*(X)$.

Our representation of $E$ is parallel to the representation of an eventually regular
semigroup $S$ (see Section~1.4 of~\cite{r30}): a semigroup is \emph{eventually regular} if each of
its members has a regular power) the kernel of which is the maximum
idempotent-separating congruence of $S$. Suppose that $\infty\notin E/\mathcal{L}'\cup E/\Rc'$, and put $X=E/\mathcal{L}'\cup
\{\infty\}$ and $Y=E/\Rc'\cup\{\infty\}$.

\begin{resultup}[Definition]\label{def:5.1}\leavevmode
\begin{enumerate}
\item[(i)] $\rho\colon E\to T(X)$, where
\[
\rho_e\colon L\mapsto\begin{cases}L_{xe}, & \text{if there exists } x\in L \text{ such that } ex=x;\\ \infty, & \text{otherwise;}\end{cases}
\]
% --- offprint page 32 ---
\item[(ii)] $\lambda\colon E\to T(Y)$, where
\[
\lambda_e\colon R\mapsto\begin{cases}R_{ex}, & \text{if there exists } x\in R \text{ such that } xe=x;\\ \infty, & \text{otherwise,}\end{cases}
\]
with $\infty$ a fixed point of both $\rho_e$ and $\lambda_e$.
\item[(iii)] $\phi\colon E\to T(X)\times T^*(Y)$, where $e\mapsto\phi_e=(\rho_e,\lambda_e)$.
\end{enumerate}
\end{resultup}

The Easdown Representation Theorem~\cite{r14} is then

\begin{result}[Theorem]\label{thm:5.2}
The mapping $\phi$ is an injective biordered set morphism from $E$ into
$\E(T(X)\times T^*(Y))$. Also $E\phi$ is a biordered subset of $\E(T(X)\times T^*(Y))$ and $E$ and $E\phi$
are isomorphic as biordered sets.
\end{result}

As a consequence of this theorem, it follows that any biordered set can at least
be realised as a biordered subset of a biordered set of some semigroup in a manner
that preserves finiteness. This representation was the main tool used by Easdown in
gaining his other characterizations. Call a semigroup $S$ \emph{idempotent-consistent} if, for
each congruence $\rho$ on $S$, every idempotent congruence class necessarily contains an
idempotent: in other words, $S$ `satisfies Lallement's Lemma'. The \emph{core} of $S$ is $\langle E\rangle$,
the subsemigroup of $S$ generated by its idempotents. Easdown and Hall~\cite{r16} went on
to prove

\begin{result}[Theorem]\label{thm:5.3}
Let $\mathcal{C}$ be a class of idempotent-consistent semigroups closed under the
taking of homomorphic images and cores. Let $E$ be any biordered set. Then $E=\E(S)$
for some $S\in\mathcal{C}$ if and only if $E\phi=\E(\langle E\phi\rangle)$ and $\langle E\phi\rangle\in\mathcal{C}$.
\end{result}

This is a powerful result, as it reduces the question of whether a biordered set $E$
arises in a certain class of semigroup to a study of the idempotents of one particular
semigroup which is constructed from $E$. Moreover, the theorem is applicable to many
interesting types of semigroup. For instance, $\mathcal{C}$ could be any of the following classes:
finite semigroups, periodic semigroups, bands, regular semigroups, completely
regular semigroups, group bound semigroups, and eventually regular semigroups. In
particular, a finite biordered set $E$ is the biordered set of some finite semigroup if and
only if no idempotents are generated in $\langle E\phi\rangle$ other than those originally given by $E$;
that is to say, if and only if $E\phi=\E\langle E\phi\rangle$. It is not necessary to check arbitrarily long
products of idempotents in order to verify this.

\begin{result}[Theorem]\label{thm:5.4}
A finite biordered set $E$ is the biordered set of some finite semigroup
$S$ if and only if $\E((E\phi)^n)=E\phi$ where $n=R(3,r)-1$, and $r=|\langle E\phi\rangle|$.
\end{result}

\begin{proof}
By Theorem~\ref{thm:5.3}, the given condition is certainly necessary. Suppose then that
$\E((E\phi)^n)=E\phi$ and let $x=e_1\phi e_2\phi\cdots e_m\phi\in(E\phi)^m$ $(e_i\in E)$ for some $m\ge n+1$
and suppose that $x\in\E(\langle E\phi\rangle)$. We proceed by induction on $m$ to show that $x\in E\phi$.
Consider the product $x_{n+1}=e_1\phi e_2\phi\cdots e_{n+1}\phi$. By Lemma~\ref{lem:1.5}, and its proof, $x_{n+1}$
% --- end of offprint page 32 ---
% --- offprint page 33 ---
has two successive consecutive products which are equal to some idempotent of $\langle E\phi\rangle$,
and so, by the given condition, to some $e\phi\in E\phi$. Replacing these two successive
products by the single idempotent $e\phi$ then yields a shorter product of idempotents
from $\langle E\phi\rangle$ which is then a member of $E\phi$ by the inductive hypothesis.
\end{proof}

\begin{result}[Corollary]\label{cor:5.5}
A finite biordered set $E$ is the biordered set of some finite semigroup
if and only if $\E((E^n)\phi)\subseteq E\phi$ for $n=(r+2)(r-1)/2$.
\end{result}

\begin{proof}
This is immediate from the previous result and a standard upper bound for
Ramsey numbers:
\[
R(m,r)\le C(m+r-2,m-1)
\]
where $C(p,q)$ denotes the binomial coefficient. In the case in point the value of $m$
is 3. This upper bound is itself a consequence of the inequality (shown in \cite{r21} to be
strict):
\[
R(m,r)\le R(m,r-1)+R(m-1,r)
\]
which is a byproduct of proving Ramsey's Theorem using a double induction on $m$
and $r$. The proof given in Section~1 was preferred as the argument was applicable to
both the finite and infinite cases. The inductive proof does however furnish a better
upper bound, and is straightforward. (See \cite[p.~3]{r21}.) Unfortunately, we have only
an exponential bound on the value of $r$, for it is bounded above by $(t+1)^t(s+1)^s$,
where $t$ and $s$ are the respective number of $\mathcal{L}'$- and of $\Rc'$-classes of $E$. A lower (but
still exponential) bound could be obtained from the standard method of constructing
a subsemigroup of the full transformation semigroup from a given set of generators,
as appears in \cite[p.~21]{r46}.
\end{proof}

The investigation of biordered sets of certain types was also undertaken
contemporaneously with Easdown's work by Tret'yakova~\cite{r57}.

The study of finite semigroups has blossomed over the past decade mainly through
the connection with language theory and pseudovarieties. This in turn has opened
the door to the development of combinatorial techniques within our subject. The
particular significance of Ramsey's Theorem has been dramatically underlined by the
two breakthroughs of Ash (\cite{r6}, \cite{r7}). We can expect therefore that future problems
will yield to applications of other deep aspects of Ramsey Theory. At least this seems
a hopeful direction.

\bigskip
\noindent Department of Mathematics\\
University of Essex\\
Wivenhoe Park\\
Colchester CO4 3SQ, England

\end{document}